\documentclass[generic]{imsart}

\RequirePackage[OT1]{fontenc}
\RequirePackage{amsthm,amsmath,amsfonts,amssymb,mathtools,thmtools}
\RequirePackage{natbib}
\RequirePackage[colorlinks,citecolor=blue,urlcolor=blue]{hyperref}
\RequirePackage{graphicx,MnSymbol,mathrsfs}

\usepackage{relsize}
\usepackage{epstopdf}
\usepackage{bm}
\usepackage{todonotes}
\usepackage{epigraph} 
\usepackage{graphicx,psfrag,epsf} 
\usepackage{subcaption}
\usepackage{tikz-cd}
\usepackage{enumerate}

\startlocaldefs

\theoremstyle{plain}                          
\newtheorem{thm}{Theorem}[section]     
\newtheorem{lemma}[thm]{Lemma}           

\newtheorem{example}[thm]{Example}   

\usepackage{todonotes}

\usepackage{booktabs}

\newcommand{\refFig}[1]{Fig.~{\ref{#1}}}
\newcommand{\refEq}[1]{Eq.~{\eqref{#1}}}

\newcommand{\refSec}[1]{Section~{\ref{#1}}}
\newcommand{\refLem}[1]{Lemma~{\ref{#1}}}

\newcommand{\refThm}[1]{Theorem~{\ref{#1}}}

\newcommand{\refEx}[1]{Example~{\ref{#1}}}

\newcommand{\refApp}[1]{Appendix~{\ref{#1}}}

\newcommand{\bibOrder}[1]{}

\newcommand{\field}[1]{\mathbb{#1}} 
\newcommand{\R}{\field{R}} 
\newcommand{\Q}{\field{Q}} 
\newcommand{\Z}{\field{Z}} 
\newcommand{\N}{\field{N}} 

\newcommand{\1}{\mathbf{1}}

\newcommand{\Ec}{\mathcal{E}}
\newcommand{\Ef}{\mathbb{E}}

\newcommand{\Fc}{\mathcal{F}}

\newcommand{\Hc}{\mathcal{H}}

\newcommand{\Nc}{\mathcal{N}}

\newcommand{\Oc}{\mathcal{O}}

\newcommand{\Pc}{\mathcal{P}}

\newcommand{\Qc}{\mathcal{Q}}
\newcommand{\Qf}{\mathbb{Q}}

\newcommand{\Sc}{\mathcal{S}}
\newcommand{\Sf}{\mathbb{S}}
\newcommand{\Tc}{\mathcal{T}}

\newcommand{\der}{\mathrm{d}}

\newcommand{\iid}{\textnormal{iid}}

\newcommand{\isDist}{\overset{\textnormal{d}}{=}}
\newcommand{\iidSim}{\overset{\iid}{\sim}}

\newcommand{\tr}{\textnormal{tr}}

\newcommand{\la}{\langle} 
\newcommand{\ra}{\rangle} 

\DeclareMathOperator{\diag}{diag}       

\newcommand{\var}{\textnormal{Var}}
\newcommand{\cov}{\textnormal{Cov}}

\newcommand{\cText}[1]{\texttt{#1}}

\newcommand{\iFi}[3]{ \ensuremath{ \, {_{1} \textnormal{F}}_{1} \left ( #1 \, ; \,  #2 \, ; \, #3 \right )}}

\newcommand{\ind}[1]{\mathbf{1} \left \{ #1 \right \}}

\definecolor{nRed}{RGB}{220,0,12}
\definecolor{nOrange}{RGB}{254,166,0}
\definecolor{nBlue}{RGB}{40,96,180}

\definecolor{mGreen}{RGB}{46,139,87}

\definecolor{mPurple}{RGB}{104,34,139}

\definecolor{mRed}{RGB}{182,68,57}
\definecolor{mOrange}{RGB}{225,124,41}
\definecolor{mGrey}{RGB}{135,141,158}
\definecolor{mYellow}{RGB}{212,175,55}
\definecolor{mBlue}{RGB}{0,191,255}

\definecolor{pRedA}{HTML}{A9011B} 
\definecolor{pRedB}{HTML}{C53211} 
\definecolor{pOrangeA}{HTML}{EF7C12} 
\definecolor{pOrangeB}{HTML}{FD8D3C} 
\definecolor{pYellowA}{HTML}{BD9E39} 
\definecolor{pYellowB}{HTML}{E7BA52} 
\definecolor{pGreenA}{HTML}{009F3F}
\definecolor{pGreenB}{HTML}{2CA02C} 
\definecolor{pBlueA}{HTML}{007BC3} 
\definecolor{pBlueB}{HTML}{54BCD1} 
\definecolor{pPurpleA}{HTML}{5F4690} 
\definecolor{pPurpleB}{HTML}{7F3C8D} 

\definecolor{nRed}{RGB}{220,0,12}
\definecolor{nOrange}{RGB}{254,166,0}
\definecolor{nBlue}{RGB}{40,96,180}

\renewcommand{\vec}[1]{\bm{#1}}

\endlocaldefs

\begin{document}

\begin{frontmatter}
\title{Growth-Rate Optimal Gaussian Mixed Exponential Martingales for One-Way ANCOVA}
\runtitle{Response-adaptive treatment allocation for \( K \)-sample testing}

\begin{aug}
\author[A]{\fnms{Alexander}~\snm{Ly}\ead[label=e1]{alexander.ly.nl@gmail.com}}
\author[B]{\fnms{Udo}~\snm{Boehm}\ead[label=e2]{U.Bohm@tilburguniversity.edu}}
\author[A,C]{\fnms{Wouter}~\snm{Koolen}\ead[label=e3]{wmkoolen@cwi.nl}}
\address[A]{Centrum Wiskunde \& Informatica\printead[presep={,\ }]{e1}}
\address[B]{Tilburg University\printead[presep={,\ }]{e2}}
\address[C]{Twente University\printead[presep={,\ }]{e3}}

\end{aug}

\begin{abstract}
We derive growth-rate optimal Gaussian mixed test martingales for the \( K \)-sample location problem that enable anytime-valid inference under response-adaptive treatment allocation. This approach is reference group invariant, growth-rate optimal, and allows for dynamic explorations based on simultaneous anytime-valid confidence sets for the population location/mean differences without additional multiplicity corrections. 
\end{abstract}

\begin{keyword}[class=MSC]
\kwdgroup[type=primary]{\kwd{62J10} 
\kwd{62L10}} 
\kwdgroup[type=secondary]{\kwd{62F03}} 
\kwd{62E10} 
\end{keyword}

\begin{keyword}
\kwd{\( e \)-values}
\kwd{response-adaptive treatment allocation}
\kwd{safe anytime-valid inference}
\kwd{sequential confidence sets}
\kwd{test supermartingales}
\end{keyword}

\end{frontmatter}

\section{Introduction}
We want to draw valid inference regarding the population location/mean \emph{differences}, between \( K \)-samples/groups, irrespective of how, why, or whether data collection has stopped. The observations are sampled one at the time as 
\begin{align}
\label{eqAnovaModel}
Y_{t} := \mu_{k_{t}} + \epsilon_{t}, \quad \epsilon_{1}, \epsilon_{2}, \ldots \text{ independent} , 
\end{align}
where with \( K \geq 2  \) at each time point \( t \in \N \), \( k_{t} \in [K] := \{ 1, \ldots, K \} \) is the group indicator and \( \mu_{k} \in \R \) is the centre of group \( k \). %
The omnibus null hypothesis states that all groups share the same, but unknown, global centre: \( \Hc_{0}: \mu_{k} = \bar{\mu} \) for all \( k \in [K] \), thus, \( \Hc_{0} : \mu_{k} - \mu_{l} = 0 \)  for all \( k, l \in [K] \). A wee bit more generally: We consider the null hypothesis \( \Hc_{0} : \mu_{k} - \mu_{l} = \varphi_{k, l}^{0} \) for all \( k, l \in [K] \) such that for all reference labels \( m \in [K] \) the postulated differences \( \varphi_{m, k}^{0} \in \R \) for \( k \in [K] \setminus \{ m \}  \) are consistently specified in the sense that \( \varphi_{k, l }^{0} = \varphi_{m, l}^{0} - \varphi_{m, k}^{0} \) for \( k, l \in [K] \). For instance, \( \varphi_{k, l}^{0} = 0 \) for all \( k,l \in [K] \) recovers the omnibus null with the unknown shared global centre \( \bar{\mu} \in \R \). 

Statistical inference for group comparisons pursues two goals. The first is to detect whether differences exist amongst the \( K \) group centres. The second is to quantify the uncertainty of the pairwise location differences \( \mu_{k} - \mu_{l} \) for all \( k, l \in [K] \). Both aims are traditionally addressed with \emph{fixed-sample} (omnibus) hypothesis tests and confidence intervals derived from an analysis of variance (ANOVA), together with multiplicity-corrected post-hoc pairwise tests, under iid normal errors assumption. Key applications arise in clinical studies, where \( \mu_{k} \) denotes the population mean response of treatment group \( k \). Similarly, \( \mu_{k} \) could represent the mean performance of the \( k \)th version of a website.

The traditional approach becomes invalid if applied sequentially as data accumulate. We bypass this issue by resorting to anytime-valid tests and confidence sequences instead, as they provide exact, finite-sample error guarantees. %
To this end, we construct test (super)martingales in their respective filtrations. We also elaborate on the ANCOVA extension when there are (nuisance) covariates: 
\begin{align}
\label{eqAncovaModel}
Y_{t} := \mu_{k_{t}} + \beta'  \acute{z}_{t} + \epsilon_{t} , \quad \epsilon_{1}, \epsilon_{2}, \ldots \text{ independent} , 
\end{align}
where \( \beta  \in \R^{p} \) are the effects of the test-irrelevant covariates \( \acute{z}_{t} \in \R^{p} \). We write \( \Pc_{A} \) for the null model with \( \epsilon_{t} \iidSim \Nc(0, \sigma^{2}) \), \( \sigma \) known, and a common unknown \( \bar{\mu} \); \( \Pc_{B} \) for the same model with \( \sigma \) unknown; and \( \Pc_{B}^{Z} \) for \( \Pc_{B} \) with nuisance covariates as in \refEq{eqAncovaModel}.

Prior research with similar aims includes \citet{lindon2025anytime}, which framed the problem in a linear model context and demonstrated that anytime-valid tests and confidence sequences can be obtained using group invariance theory developed by \citet{perez2024estatistics}. While group invariance arguments provide a theoretical foundation, they do not inherently clarify how anytime-valid type I error control can be maintained in unbalanced settings, as is common in adaptive designs where group allocation at time \( t \) is allowed to depend on the information derived from the responses up to time \( t-1 \). The linear model framework is also too broad to reveal how the one-dimensional growth-rate optimality criterion extends to \( K \)-samples. Also related are \citet{ramdas2026log, shekhar2023nonparametric} which focuses on the nonparametric hypothesis of equal distributions in the \( K=2 \) case, thus, more general than our focus on location differences.  

We extend the grow criterion to the \( K \)-sample problem. The solution provides insights on how test martingales for broader classes of error distributions could be constructed, yielding tests and confidence sets that are (i) anytime-valid, even under response-adaptive treatment allocation; (ii) invariant to labelling; (iii) growth-rate optimal; and (iv) suitable for inference on pairwise differences without additional multiplicity corrections. By removing the need to fix the sample size in advance, our procedures give researchers the flexibility to stop experiments as soon as sufficient evidence has been gathered, or to continue collecting data when needed. This makes experimental research more efficient, saves resources, and reduces research waste, all without compromising the reliability of the conclusions.

The paper is organised as follows: \refSec{secEValueTheory} reviews the necessary concepts of \( e \)-values for anytime-valid inference. %
\refSec{secResultsSimple} presents the results in the simplest case with identical and independent Gaussian errors with a known variance. This is followed by a brief discussion on its implications and limitations. \refSec{secAncova} shows how these results extend naturally to the ANCOVA setting: unknown variances and nuisance (i.e. test-irrelevant) covariates. %
\refSec{secConclusion} concludes and provides hints at further extensions that are currently under research. Proof sketches for theorems appear in the main text, while full proofs for the theorems and lemmas are in the appendix.

\section{\( E \)-variables and test (super)martingales}
\label{secEValueTheory}
We review the basic notions of \( e \)-based inference \citep[e.g.][]{ly2025tutorial, ramdas2023game} and apply them to the simple case associated to the \( K=1 \)-sample problem, which we generalise in the remainder of this manuscript. 

Let \( Y^{n_{1}} := (Y_{1}, \ldots, Y_{n_{1}}) \) denote a set of random variables of size \( t = n_{1} \) and let \( \Pc \) be a collection of (null) distributions we want to test. To maintain type I error control during sampling, we consider test (super)martingales formed by products of (conditional) \( E \)-variables, a non-negative statistic \( O(Y^{n_{1}}) \) such that %
\begin{align}
\sup_{P \in \Pc} \Ef_{P} [ O(Y^{n_{1}}) ] \leq 1 . 
\end{align}
Let \( \Fc := (\Fc_{0}, \Fc_{1}, \Fc_{2}, \ldots )  \) be a filtration with \( \Fc_{0} \) trivial. We call a non-negative process \( E := (E_{0}, E_{1}, E_{2}, \ldots) \) a (discrete time) test (super)martingale of \( \Pc \), if \( E_{0} = 1 \), and if for all \( P \in \Pc \) and \( m \in \N \)
\begin{align}
\label{eqTestMartingale}
\Ef_{P} [ E_{m}  \, | \, \Fc_{m-1} ] \leq E_{m-1} \text{ almost surely (a.s.).}
\end{align}
Below we index processes by \( \N \) and leave \( E_{0} := 1 \) and the trivial \( \Fc_{0} \) implicit. For instance, the process \( E \) defined by the running product \( E_{m} := \prod_{b=1}^{m} O_{b} \), %
is a test (super)martingale of \( \Pc \) with respect to \( \Fc \), if \( O_{1}, O_{2}, \ldots \) is a sequence of conditional \( E \)-variables relative to \( \Fc \), thus, if \( \sup_{P \in \Pc } \Ef_{P} [ O_{b}  \, | \, \Fc_{b-1}] \leq 1 \) for all \( b \in \N \). %
We call \( E \) a test martingale of \( \Pc \) if \refEq{eqTestMartingale} holds with equality for all \( P \in \Pc \) and \( m \in \N \). Note that \( m \) counts the number of factors \( O_{b} \) each allowed to depend on more than one observations \( n_{b} \geq 1 \). 

By non-negativity of \( E \), Doob's optional stopping theorem holds for the collection of all (not just finite) stopping times \( \Tc  \) with respect to \( \Fc \) \citep[e.g.,][]{meyer1966probability}. This means that test (super)martingales have the \( E \)-process property \citep[e.g.,][]{ramdas2023game}:
\begin{align}
\label{eqDefEProcess}
\text{For all } \tau \in \Tc, P \in \Pc : \Ef_{P}[ E_{\tau} ] \leq 1 , 
\end{align}
and Markov's inequality implies that 
\begin{align}
\label{eqMarkov}
\text{For all } \tau \in \Tc, P \in \Pc : P( E_{\tau} \geq 1/\alpha)  \leq \alpha .
\end{align}
Applying \refEq{eqMarkov} to the first-passage time \( \tau_{\alpha} := \inf \{ m  \, : \, E_{m} \geq 1/\alpha \}  \) yields Ville's inequality: 
\begin{align}
\label{eqVille}
\text{For all } P \in \Pc : P( \text{There exists a time } m  \, : \, E_{m} \geq 1/\alpha) \leq \alpha . 
\end{align}
The class of all \( E \)-processes \( \Ec(\Pc) \) includes the trivial process \( E \equiv 1 \), and \( \Ec(\Pc) \) is closed under mixtures. If each tuning parameter \( \delta \) in some set \( \Delta \) leads to a non-negative processes \( E^{\delta} \) with property \refEq{eqDefEProcess}, then by Tonelli's theorem, so does \( E^{\pi} = (E^{\pi}_{1}, E^{\pi}_{2}, \ldots) \), where \( E^{\pi}_{m} = \int_{\Delta} E^{\delta}_{m} \der \pi(\delta) \). 

To select an \( E \)-variable amongst a given family, we use the \emph{growth rate optimality condition}. Let \( \Ec_{n}(\Pc) \) denote the class of all \( E \)-variables of \( \Pc \) that are functions of \( Y^{n} \), and let \( \Qc \) be a collection of alternative distributions, then we call \( E^{*} \) the growth rate optimal in worst case \( E \)-variable \citep[henceforth, grow, e.g.][]{grunwald2024safe} amongst the family \( \Sc_{n} \subset \Ec_{n}(\Pc) \) if it solves 
\begin{align}
\label{eqGroCriterion}
\sup_{E \in \Sc_{n} } \inf_{Q \in \Qc} \Ef_{Y^{n_{1}} \sim Q} [ \log E(Y^{n_{1}}) ] .
\end{align}
When \( \Qc = \{ Q \} \) and \( \Sc_{n} = \Ec_{n}(\Pc) \), then \( E^{*} \) is also known as the numeraire \( E \)-variable \citep{larsson2025numeraire}. 

\subsection{Optimal \( E \)-variables and confidence sequences in the \( K=1 \)-sample setting}
\label{secOneSample}
Consider the simple setting with \( \Hc_{0} : Y_{t} - \mu_{0} \iidSim P:=\Nc(0, \sigma^{2})  \) with density \( p \). Any likelihood ratio \( \tfrac{q(y^{n_{1}} - \mu_{0})}{p(y^{n_{1}} - \mu_{0})} \), with \( q \) a (sub)density function, defines an \( E \)-variable. The canonical alternative model is 
\begin{align}
\label{eqAlternativeZKIs1}
\Hc_{1} : Y_{t} - \mu_{0} \iidSim \Qf \in \{ \Qc := \Nc( \sigma \delta, \sigma^{2}) \, | \, |\delta | \geq \delta_{\min} \} ,
\end{align}
where \( \delta := (\mu - \mu_{0}) / \sigma \) and \( \delta_{\min} > 0 \) some given minimal clinical relevant effect size. The grow \( E \)-variable, amongst \( \Ec_{n_{1}}(P) \), is the \emph{exponential martingale} averaged over the two-point distribution \( \pi^{*}(\delta) = \frac{\ind{\delta = \pm \delta_{\min}}}{2} \):
\begin{align}
\label{eqGrowMixture}
E^{*}(Y^{n_{1}}) = & \int \exp \Big ( \delta \sum_{i=1}^{n_{1}} \tfrac{Y_{i} - \mu_{0}}{\sigma} - \frac{ n_{1} \delta^{2} }{2} \Big ) \der \pi^{*}(\delta)  \\
= & e^{-\tfrac{ n_{1} \delta_{\min}^{2}}{2}} \cosh \big ( \delta_{\min} n_{1} \tfrac{ \bar{Y}_{n_{1}} - \mu_{0} }{\sigma} \big ) . 
\end{align}
Because \( E^{*}(Y^{n_{1}}) \) is a pivotal quantity, we can invert \refEq{eqVille} to yield a confidence sequence that covers \( \mu \) with \( 1-\alpha \) coverage uniformly across time given by 
\begin{align}
\nonumber
\cText{cs}_{n_{1}}(1-\alpha) = & \big [ \bar{y}_{n_{1}} \pm W_{\delta_{\min}}( n_{1} ) \big ], \quad W_{\delta_{\min}}( n_{1} ) := \frac{\sigma}{ n_{1} \delta_{\min} } \cosh^{-1} \Big ( \frac{ \exp( \tfrac{n_{1} \delta_{\min}^{2}}{2})}{\alpha} \Big ). 
\end{align}
Unfortunately, for any \( \delta_{\min} > 0 \), \( W_{\delta_{\min}}(n_{1}) \rightarrow \sigma \delta_{\min} / 2 > 0 \) as \( n_{1} \rightarrow \infty \). 

To resolve this issue, we use the optimal \( E \)-variable amongst a strictly smaller class \( \Sc_{n_{1}}(P) \subset \Ec_{n_{1}}(P) \) instead. In particular, we consider Gaussian mixtures \( E^{g} \) defined by \refEq{eqGrowMixture} with \( \Nc(0, g) \), \( g > 0 \) in place of \( \pi^{*} \). A direct calculation shows that the growth rate optimal \( E \)-variable amongst \( \Sc_{n_{1}}(P) \) with respect to the alternatives in \refEq{eqAlternativeZKIs1} is 
\begin{align}
\label{eqGaussianMixtureOneSample}
E^{g*}(Y^{n_{1}}) := (1 +  g n_{1} )^{-\tfrac{1}{2}} \exp \Big ( \frac{ g n_{1} Z_{n_{1}}^{2}}{2 (1 + g n_{1} )}  \Big ),  
\end{align}
where \( Z_{n_{1}} := \tfrac{\sqrt{ n_{1} }}{\sigma} (\bar{Y}_{n_{1}} - \mu_{0}), g = \delta_{\min}^{2}  \). The associated confidence sequence is consistent, as for all \( g > 0 \) its width \( W_{g}(1- \alpha) = \frac{\sigma}{\sqrt{n_{1} }} \sqrt{ ( 1 + \tfrac{1}{g n_{1} }) \log ( \tfrac{ 1+ g n_{1} }{\alpha^{2}})}  \) shrinks to zero as \( n_{1} \rightarrow \infty \). 

The exponential martingales above are derived from the simple normal null model \( Y_{t} - \mu_{0} \iidSim P = \Nc(0, \sigma^{2}) \), but error guarantees of the resulting anytime-valid tests and confidence sequences (automatically) extend to the larger class of sub-Gaussian random variables. This is partially due to \( Y_{t} - \mu_{0} \) being zero-centred, and the exponential form being a martingale with respect to the (raw) data filtration \( \Fc_{n} := \sigma(\{ Y_{t} \}_{t \in [n_{1}]}) \) with data points being observed one after another. Both the filtration and how data are being centred is crucial when extending the \( K=1 \)-sample exponential martingale to \( K \geq 2 \) groups. %

\section{Sequential \( K \)-sample testing: \( \Pc_{A} \) normal errors with \( \sigma \) known}
\label{secResultsSimple}
For the warmup, we assume normally distributed observations \( Y_{t} \iidSim \Nc(\mu_{k_{t}}, \sigma^{2}) \). Additional notation is needed to study how the change from time \( t \) to \( t+1 \) affects the \( K \) groups and to summarise the data with respect to the groups when \( t=n \). A tilde is used to refer to objects dealing with \( K \) dimensions, whereas bold face symbols deal with \( K-1 \) dimensional objects. 

As elaborated on below, we can arbitrarily choose a reference group ``1'' and parametrise \( \mu_{k_{t}} := \mu_{1} - \vec{e}_{k_{t}}' \vec{\varphi} \) for \( k_{t} \in [K] \), where \( \tilde{e}_{k} \in \R^{K} \) is a standard basis vector with 1 in row \( k \), and \( \vec{e}_{k} \in \R^{K-1} \) is \( \tilde{e}_{k} \) with the first row removed, and where \( \tilde{\varphi}:= ( \varphi_{1}, \ldots, \varphi_{K}) \in \R^{K} \) with \( \varphi_{k} := \mu_{1} - \mu_{k} \) for \( k \in [K] \) and \( \tilde{\varphi} = (0, \vec{\varphi}) \). 

At time \( t \) we have seen labels \( k^{t} := (k_{1}, \ldots, k_{t}) \) and relative sample sizes \( \tilde{q}_{t} := (q_{1, t} , \vec{q}_{t}) \in \R^{K} \), where \( q_{k, t} := n_{k}(t)/ t \) with \( n_{k}(t) := \sum_{s=1}^{t} \ind{ k_{s} = k } \) the number of observations drawn from group \( k \) up to time \( t  \). For notational clarity we drop the subscript \( t \) when \( t=n \), and then summarise the data by \( \vec{R}:= (\bar{Y}_{1} - \bar{Y}_{2}, \ldots, \bar{Y}_{1} - \bar{Y}_{K}) \in \R^{K-1} \), where \( \bar{Y}_{k} := \frac{1}{n_{k}} \sum_{i=1}^{n_{k}} Y_{k, i} \) is the sample mean of group \( k \) at \( t=n \). The dimensionality reduction can be described by the matrix 
\begin{align}
\label{eqKToKMinusOneProjection}
C= \begin{pmatrix}
1 & -1 & 0 & \ldots & 0 \\
1 & 0 & -1 & \ldots & 0 \\
\vdots & \vdots & \vdots & \ddots & \vdots \\
1 & 0 & 0 & \ldots & -1
\end{pmatrix}
\in \R^{K-1 \times K} ,
\end{align}
as \( \vec{\varphi} = C \tilde{\mu} \) and \( \vec{R} = C \tilde{Y} \), where \( \tilde{\mu}:= (\mu_{1}, \ldots, \mu_{K}) \in \R^{K} \) and \( \tilde{Y} := (\bar{Y}_{1}, \ldots, \bar{Y}_{K} ) \in \R^{K} \). Analogously, we have the (full relative) effective sample size matrices \( \tilde{Q}_{t} := \diag(\tilde{q}_{t}) - \tilde{q}_{t} \tilde{q}_{t}' \in \R^{K \times K} \) and \( Q_{t} := \diag(\vec{q}_{t}) - \vec{q}_{t} \vec{q}_{t}' \), which at \( t=n \) is
\begin{align}
Q := \begin{pmatrix}
q_{2} (1- q_{2}) & - q_{2} q_{3} & \ldots & - q_{2} q_{K} \\
- q_{2} q_{3} & q_{3} (1- q_{3}) & \ldots & - q_{3} q_{K} \\
\vdots & \vdots & \ldots & \vdots \\
-q_{K} q_{2} & - q_{K} q_{3} & \ldots & q_{K} (1- q_{K})
\end{pmatrix} %
\in \R^{(K-1) \times (K-1)} . %
\end{align}

\begin{thm}[Anytime-valid tests of \( \Pc_{A} \)]
\label{thmSaviA}
For any \( \vec{\delta} := \tfrac{1}{\sigma} \vec{\varphi} \in \R^{K-1}  \), the process \( E^{\vec{\delta}, A}:= ( E^{\vec{\delta}, A}_{t})_{t \in \N} \), where 
\begin{align}
\label{eqKExponentialMartingale}
E^{\vec{\delta}, A}_{n} =  \exp ( S_{n} - \tfrac{1}{2} V_{n}),  \text{ with } S_{n} := n \tfrac{\vec{R}}{\sigma} ' Q \vec{\delta} ,  \text{ and } V_{n}:= n \vec{\delta}' Q \vec{\delta}, 
\end{align}
 is a test martingale of \( \Pc_{A} \) %
 that models the errors as \( \epsilon_{t} \iidSim \Nc(0, \sigma^{2}) \), with \( \sigma^{2} \) known, %
in the filtration \( \Fc_{A} := (\Fc_{A, t})_{t \in \N} \) that at time \( t=n \) is generated by differences \( \Fc_{A,n} := \sigma ( \{ Y_{t} - Y_{1} \}_{t \in [2:n]} ) \). \( \hfill \diamond \)
\end{thm}

\begin{proof}
\refApp{appthmSaviA} shows that \refEq{eqKExponentialMartingale} is a (marginal) likelihood ratio. The trick is to apply a (lower) Helmert matrix \( H_{n} \), i.e. \refLem{lemHelmertMatrix}, to the \( n \) random variables \( Y^{n} \) \citep{brown1975techniques}, as opposed to the \( K \) sample means as is typically done when studying contrast. For \( n \geq 2 \) we get the key identity%
\begin{align}
\label{eqSnTime}
S_{n}= & \sum_{t=2}^{n} \vec{x}_{t}' \vec{\delta} \tfrac{W_{t}}{\sigma} =  \tfrac{1}{\sigma} \vec{R}' n Q \vec{\delta}, %
\end{align}
where %
\begin{align}
\vec{x}_{t} := \sqrt{\tfrac{t-1}{t}} ( \vec{q}_{t-1} - \vec{e}_{k_{t}}) \in \R^{K-1}, \quad W_{t} := \sqrt{\tfrac{t-1}{t}} ( Y_{t} - \bar{Y}_{t-1}) \in \R .
\end{align}
\refEq{eqSnTime} yields the factorisation \( E^{\vec{\delta}, A}_{n+1} = O_{n+1}^{\vec{\delta}, A} E^{\vec{\delta}, A}_{n}  \), where %
\begin{align}
\label{eqProduct}
O_{n+1}^{\vec{\delta}, A} := & \exp \Big ( \sqrt{ \tfrac{ n}{n+1}} ( \bar{\delta}_{n} - \delta_{k_{n+1}}) \tfrac{ W_{n+1}}{\sigma} - \tfrac{n}{2 (n+1)} ( \bar{\delta}_{n} - \delta_{k_{n+1}})^{2} \Big ) ,
\end{align}
where \( \bar{\delta}_{t} := \tfrac{1}{t} \sum_{s \leq t} \delta_{k_{s}} = \sum_{k=1}^{K} q_{k, t} \delta_{k}  \) with \( \delta_{1} := 0 \). Since \( W^{t} := (W_{2}, \ldots, W_{t}) = H_{t} Y^{t} \in \R^{t-1} \) and \( H_{t} H_{t}' = I_{t-1} \) for \( t \geq 2 \), the assumption \( \epsilon_{t} \iidSim \Nc(0, \sigma^{2}) \) implies that \( \tfrac{1}{\sigma} W_{t} \sim \Nc ( \vec{x}_{t} ' \vec{\delta}, 1) \) are independent. Thus, under every null distribution \( P \in \Pc_{A} \), \( \tfrac{1}{\sigma} W_{n+1} \) is standard normal and independent of \( \Fc_{A, n} = \sigma(W^{n}) \), hence, for every \( P \in \Pc_{A} \): \( \Ef_{P}[ O_{n+1}^{\vec{\delta}, A} \, | \, \Fc_{A, n}] = 1 \) and \( E^{\vec{\delta}, A} \) is a product martingale. %
\end{proof}
The product form \refEq{eqProduct} guarantees type I error control under response-adaptive group allocation, thus, allows 
\( k_{t} \) 
to depend on external randomisation and \( Y_{2} - Y_{1}, \ldots, Y_{t-1} - Y_{1} \). %
Note that the prototypical exponential martingale \refEq{eqKExponentialMartingale} depends on pairwise differences \( \vec{R} \) and \( \vec{\delta} \), which makes it shift-invariant: For any \( c_{1}, c_{2} \in \R \) shifting \( \mu_{k} + c_{1} \) for all \( k \in [K] \) leads to the same \( \vec{\delta} \) and \( E^{\vec{\delta}, A}(Y^{t})  = E^{\vec{\delta}, A}(Y^{t}+c_{2}) \) at each \( t \). The key identity \refEq{eqSnTime} allows us to convert any tuning parameter \( \tilde{\mu} \in \R^{K} \) via \( \vec{\delta} = C \tfrac{1}{\sigma} \tilde{\mu} \) into ``bets'' \( \vec{x}_{t}' \vec{\delta} \) and prediction error \( W_{t} \) \citep[e.g.][]{waudby2024estimating} based on the groups that have been selected by time \( t \). %

To optimally select the tuning parameter \( \vec{\delta} \), we let \( \Qf \) be a normally distributed alternative with the same known \( \sigma^{2}  \) as in \( \Pc_{A} \), but with mean differences \( \vec{\varphi}^{*} \) such that \( \varphi_{1, k}^{*} := \mu_{1} - \mu_{k}  \neq 0 \) for some \( k \in [K] \). The \( \Qf \)-growth-rate optimal \( E \)-variable is \( E^{\vec{\delta}_{s}, A}(Y^{n}) \) with \( \vec{\delta}_{s} = \vec{\varphi}^{*} / \sigma \). As for \( K=1 \) this leads to a confidence set that does not shrink, whereas Gaussian mixtures based on \( \pi(\vec{\delta}) = \Nc_{K-1}(0, g J) \) do, where \( g >0 \) is a remaining tuning parameter, 
\begin{align}
\label{eqPriorVariance}
J := %
\begin{pmatrix}
1 & 1/2 & \ldots & 1/2 \\
1/2 & 1 & \ldots & 1/2  \\
\vdots & \vdots & \ddots & \vdots \\
1/2 & 1/2 & \ldots & 1 
\end{pmatrix}
\text{, and where } %
A := \begin{pmatrix}
1  & \tfrac{-1}{K-1} & \ldots & \tfrac{-1}{K-1} \\
\tfrac{-1}{K-1} & 1 & \ldots & \tfrac{-1}{K-1} \\
\vdots & \vdots & \ddots & \vdots \\
\tfrac{-1}{K-1} & \tfrac{-1}{K-1} & \ldots & 1
\end{pmatrix} .
\end{align}
Observe that \( J^{-1} = v A \), \( v:=\frac{2 (K-1)}{K} \). 

\begin{thm}[Optimal labelling-invariant Gaussian mixtures]
\label{thmLabellingInvariance}
For all \( g > 0 \), the Gaussian mixed test martingale \( E^{g, A} = (E^{g, A}_{1}, \ldots ) \) based on \( \pi(\vec{\delta}) = \Nc_{K-1}(0, g J) \) is labelling invariant, thus, yields the same \( e \)-value regardless of the choice of reference group. At time \( t=n \) %
\begin{align}
\label{eqGaussMixtureA}
E^{g, A}(Y^{n}) & = \Big ( \tfrac{K}{2^{K-1}}  | g n Q + v A | \Big )^{-\tfrac{1}{2}} \exp \Big ( \tfrac{g n }{2} \vec{Z}' Q^{1/2 \prime } [g n Q + v  A]^{-1} Q^{1/2} \vec{Z} \Big )
\end{align}
where \( | \cdot | \) is the determinant, \( Q^{1/2} \) the lower Cholesky factor of \( Q  \in \R^{K-1 \times K-1} \), and \( \vec{Z} := \tfrac{\sqrt{n}}{\sigma} Q^{1/2 \prime } \vec{R} \) is the \( K \)-sample generalisation of the ordinary \( Z \)-statistic. 

Let \( \Qf \) be a given alternative with \( \vec{\delta} \neq 0 \), then the \( \Qf \)-growth-rate optimal \( E^{g, A}(Y^{n}) \) has tuning parameter 
\begin{align}
g = \tfrac{2}{K} \vec{\delta} ' A \vec{\delta} + \tfrac{4}{K n } \Big ( \tr [ A Q^{-1} ] - (K-1) \tfrac{ \vec{\delta} ' A Q^{-1} A \vec{\delta}}{ \vec{\delta} ' A \vec{\delta}} \Big ) + \Oc ( n^{-2}) . 
\end{align}
The correction term depends on \( Q \), but vanishes as soon as \( A Q^{-1} \) is proportional to the identity. In particular, in the balanced case \( g = \tfrac{2}{K} \vec{\delta} ' A \vec{\delta} \) exactly.  \( \hfill \diamond \)
\end{thm}

\begin{proof}
The form \( E^{g, A}_{n} \) follows from the multivariate Gaussian integral. Labelling invariance follows from \( J:=\tfrac{1}{2} CC' \). Optimality follows from matrix differentiation (\refApp{appThmLabellingInvariance}). 
\end{proof}

The naive choice \( \pi(\vec{\delta}) \sim \Nc_{K-1}(0, \breve{g}I) \) yields an \( E^{\breve{g}} \) that is reference group dependent, since \( \vec{\delta} \) depends on the arbitrarily chosen label 1. 

\begin{thm}[Growth-rate optimality in worst case \( E^{\vec{\delta}_{s}, A}_{n} \) and \( E^{g_{s}, A}_{n} \)]
\label{thmGrowExtensionZ}
We refer to \( \vec{\delta}_{s} \) as the savi test defining tuning parameter to distinguish it from a data governing \( \vec{\delta} \). Let \( n \) and the sequence of labels \( k^{n} \), thus, \( Q \), be given. The \( E \)-variable \( E^{\vec{\delta}_{s}, A}_{n} \) is growth-rate optimal in the worst case amongst \( \Ec_{n}(\Pc_{A}) \) for all normal alternatives \( \Qf \) that have data governing parameters \( \vec{\delta} \) that point in the direction of the tuning parameter \( \vec{\delta}_{s} \) and are at least that large in that direction, thus, all \( \vec{\delta} \) from the half space 
\begin{align}
\Hc(\vec{\delta}_{s}) := \Big \{ \vec{\delta} \in \R^{K-1}  \, : \, \vec{\delta} ' Q \vec{\delta}_{s} \geq \vec{\delta}_{s}' Q \vec{\delta}_{s} \Big \} . 
\end{align}
The \( E \)-variable \( E^{g_{s}, A}_{n}  \), where \( g_{s} \) is optimised for \( \vec{\delta}_{s} \), is growth-rate optimal in the worst case amongst \( \pi(\vec{\delta}) = \Nc(0, g J) \) mixtures for data governing \( \vec{\delta} \in \Delta(g_{s})  \) %
\begin{align}
\Delta(g_{s}) := \{ \vec{\delta} \in \R^{K-1}  \, : \, \vec{\delta}' V_{g_{s}} \vec{\delta} \geq \vec{\delta}_{s}' V_{g_{s}}  \vec{\delta}_{s} \Big \} , 
\end{align}
thus, \( \vec{\delta} \) outside an ellipsoid through \( \pm \vec{\delta}_{s} \), where in general \( V_{g} = g n^{2} Q ( g n Q + v A)^{-1} Q  \), and \( V_{g} := \frac{g n^{2} (K-1)}{ K^{2} ( g n + 2 K)} A \) in the balanced case, since then \( Q = \tfrac{K-1}{K^{2}} A \). \( \hfill \diamond \)
\end{thm}

\begin{proof}
The two sets have \( \vec{\delta}_{s}  \) as their least favourable element in terms of \( \eta(\vec{\delta}, \vec{\delta}_{s}) := \Ef_{\vec{\delta}} [ \log E^{\vec{\delta}_{s}, A}_{n}] \) and \( \eta(\vec{\delta}, g_{s}) := \Ef_{\vec{\delta}} [ \log E^{g_{s}, A}_{n}] \), respectively, see \refApp{appGrowExtensionZ}. 
\end{proof}

\refThm{thmGrowExtensionZ} yields a default for \( g \) in terms of a minimal clinically relevant difference. Suppose that we want to detect that any two groups differ by at least \( d > 0 \) standard deviations. In the balanced case \( \Delta(g_{s}) = \{ \vec{\delta} \in \R^{K-1} \, : \, \vec{\delta}' A \vec{\delta} \geq \vec{\delta}_{s}' A \vec{\delta}_{s} \} \), and with \( \delta_{1} := 0 \)
\begin{align}
\label{eqWorstCaseG}
\min \Big \{ \tfrac{2}{K} \vec{\delta}' A \vec{\delta} \, : \, \max_{k, l \in [K]} | \delta_{k} - \delta_{l} | \geq d \Big \} = \frac{d^{2}}{K-1} ,
\end{align}
which is attained when two groups are \( d \) apart and all others are halfway. Hence, \( g = d^{2}/(K-1) \) is growth-rate optimal in the worst case over this set of alternatives amongst the \( \Nc_{K-1}(0, g J) \) mixtures. This least favourable configuration is \citeauthor{cohen1988statistical}'s \citeyearpar{cohen1988statistical} pattern of minimum variability with effect size \( f = d / \sqrt{2 K} \).

\begin{thm}[\( K \) to \( K-1 \) sample consistency]
\label{thmKConsistency}
Let \( Y_{1,i} \iidSim \Nc(\mu_{1}, \sigma^{2}) \) for \( i \in [n_{1}] \), and \( \bar{y}_{2}, \ldots, \bar{y}_{K} \) with \( n_{2}, \ldots, n_{K} \) fixed. Then \( E^{g, A}( \tfrac{\bar{Y}_{n_{1}} - \bar{y}_{2} }{\sigma}, \ldots, \tfrac{\bar{Y}_{n_{1}} - \bar{y}_{K} }{\sigma} ) \) converges in probability to 
\begin{align}
\label{eqKConsistencyLimit}
\tilde{E}^{g, A}_{n_{2}, \ldots, n_{K}} ( \vec{r} ) := | I_{K-1} + g J D |^{-\tfrac{1}{2}} \exp \Big ( \tfrac{g}{2} \vec{r}' D ( I_{K-1} + g J D )^{-1} J D \vec{r} \Big ), 
\end{align}
where \( D := \diag(n_{2}, \ldots, n_{K}) \), evaluated at \( \vec{r} = ( \tfrac{ \mu_{1} - \bar{y}_{2} }{\sigma}, \ldots, \tfrac{ \mu_{1} - \bar{y}_{K} }{\sigma}) \), as \( n_{1} \rightarrow \infty \). This is the mixture of \( K-1 \) one-sample exponential martingales against the null hypothesis that each population mean \( \mu_{l} \), \( l \in [2:K] \), equals the known \( \mu_{1} \), with the same prior \( \Nc_{K-1}(0, g J) \); for \( K=2 \) it is \refEq{eqGaussianMixtureOneSample}. \( \hfill \diamond \)
\end{thm}

\begin{proof}
By dominated convergence theorem and the continuous mapping theorem \citep{van1998asymptotic} this actually holds for all \( \pi(\delta) \), see \citet{ly2018phd, pena2018phd} for details regarding \( K \) to \( K-1 \) sample consistency and \citet{dablander2024default} when testing homogeneity of scales of \( K \) groups. 
\end{proof}

\subsection{Implications and limitations}
\subsubsection{Implications} 
\label{secImplications}
The results lend themselves to a dynamic approach to a classical problem. \refThm{thmSaviA} allows us to allocate sampling effort to the groups judged most different, based on the information generated by \( \Fc_{A} \), all without sacrificing type I error control. %
Suppose we run a clinical trial with multiple arms with the standard comparison against the control group. During sampling we might discover that multiple treatments perform better than control. Researchers can then switch the reference group to one of these promising treatment arms by relabelling and continue sampling from the other groups of interest. \refThm{thmLabellingInvariance} shows that nothing is lost due to this shift in inferential focus. This dynamic approach differs from the traditional ANOVA procedure, which relies on fixed sample sizes and requires data collection to be terminated for the analysis to yield valid inferences. Subsequent inference regarding pairwise differences is then truly post-hoc and requires multiplicity corrections. 

\begin{figure}[ht]
\begin{tabular}{cc}
    \begin{minipage}{.48 \textwidth}
	    \centering
	    \includegraphics[width= \linewidth]{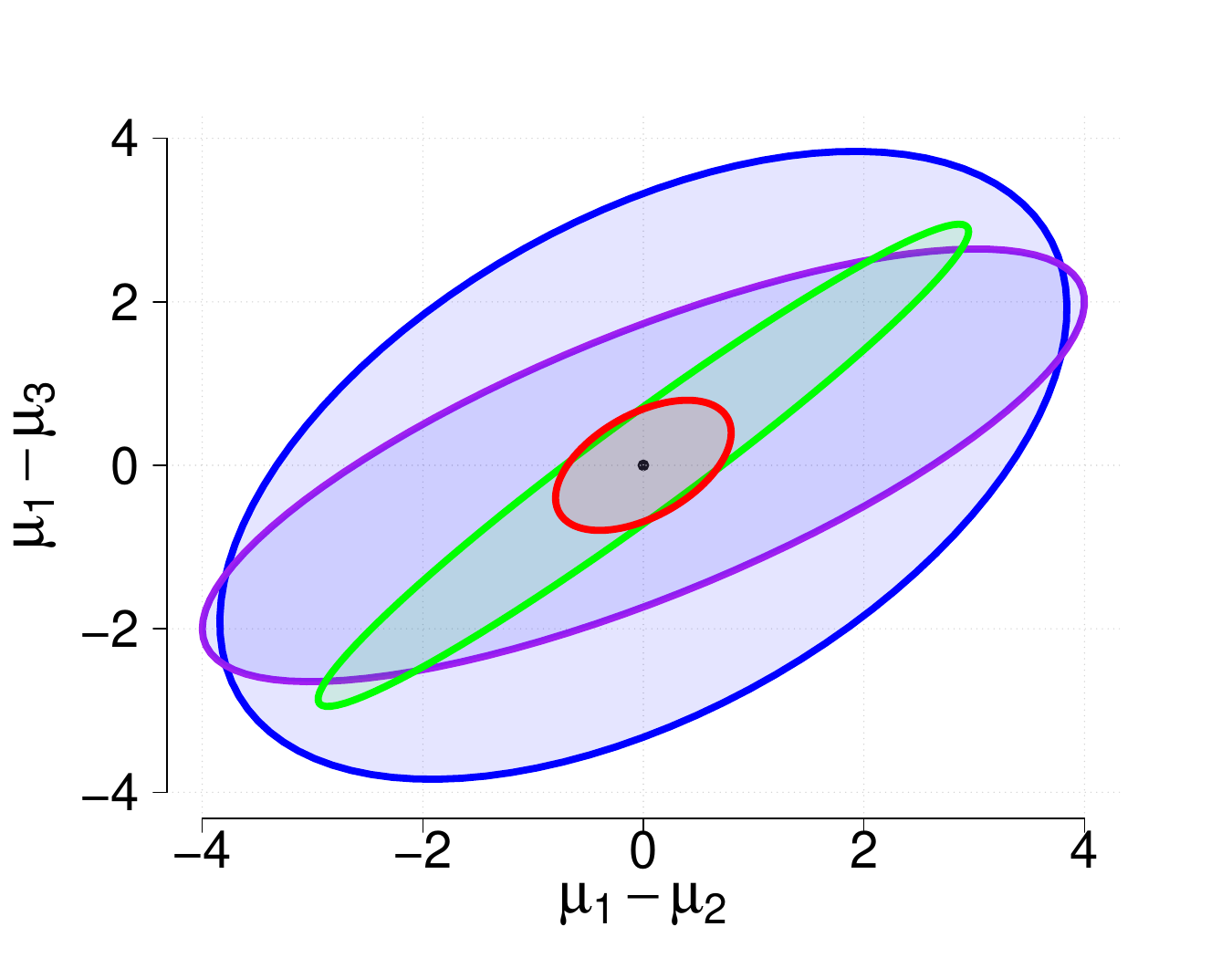}
    \end{minipage}  & %
    \begin{minipage}{.48 \textwidth}
	    \centering
	    \includegraphics[width=\linewidth]{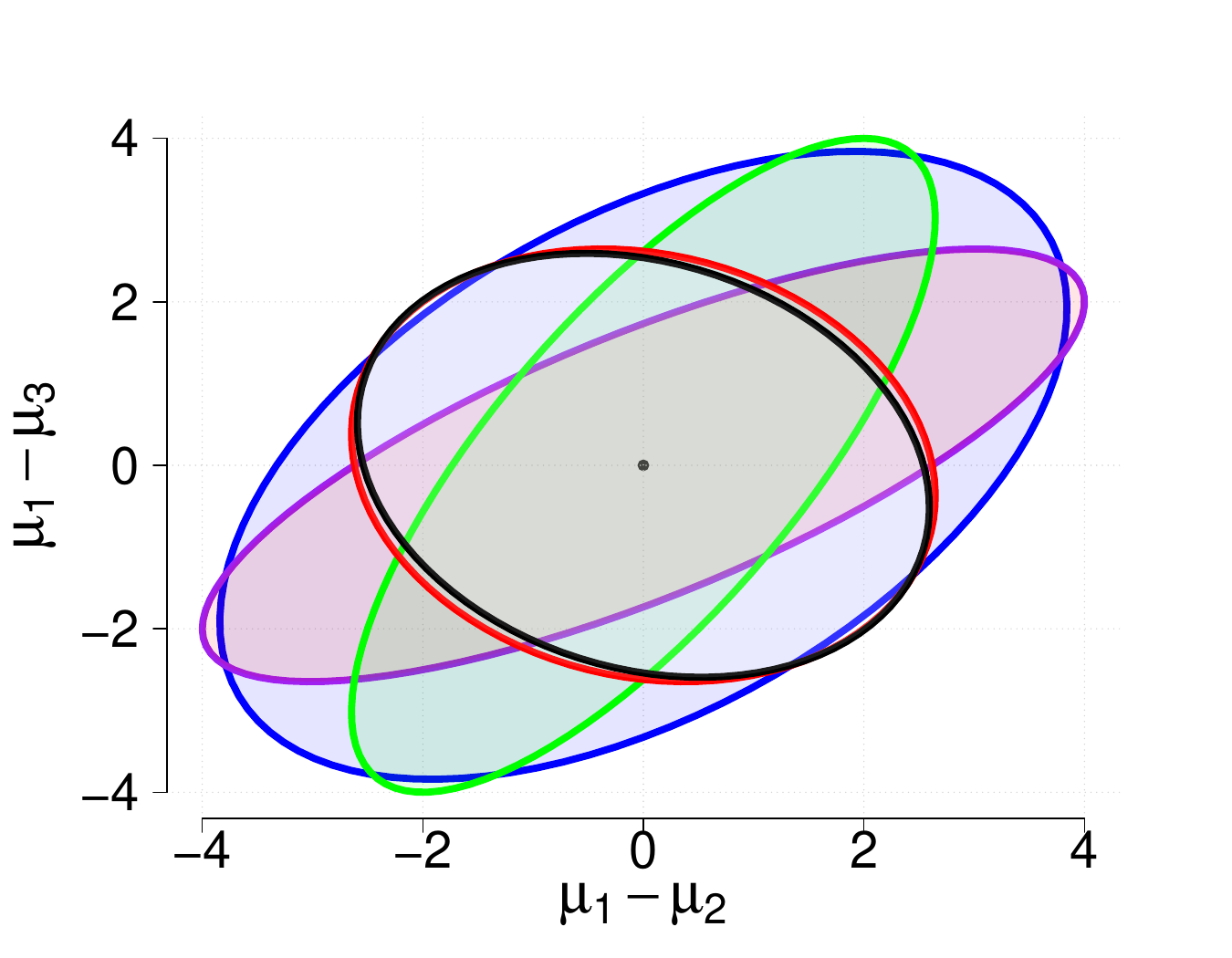}
    \end{minipage}  %
\end{tabular}
\caption{Both panels illustrate how the marginal widths of a 95\% confidence ellipsoid change as \( n_{k} \) increases. The black dot represents the center of the confidence ellipsoid, which in practice changes as \( n_{k} \) changes. To illustrate the change in marginal widths, it is fixed to 0. In both panels, the big blue ellipsoid corresponds to \( n_{1} = n_{2} = n_{3} = 2 \). Left panel: A progressive change in sample sizes. The purple ellipsoid corresponds to \( n_{1} = 2, n_{2} = 2, n_{3} = 40 \), the green ellipsoid corresponds to \( n_{1} = 2, n_{2} = 40, n_{3} = 40 \), and the red ellipsoid corresponds to \( n_{1} = n_{2} = n_{3} = 40 \). Right panel: The marginal widths of the confidence ellipsoid shrink according to the group from which samples are drawn. The purple ellipsoid corresponds to \( n_{1} = 2, n_{2} = 2, n_{3} = 40 \), whereas sampling from the second group yields the green ellipsoid corresponding to \( n_{1} =2, n_{2} = 40, n_{3} = 2 \) instead. Similarly, the red ellipsoid corresponds to \( n_{1} = 40, n_{2} = 2, n_{3}=2 \). The black ellipsoid corresponds to \( n_{1} = 7e10, n_{2} = 2, n_{3}=2 \) and illustrates how the decrease in uncertainty regarding the mean differences is bounded by the information provided by \( n_{2} = n_{3} = 2 \) as predicted by \refThm{thmKConsistency}.%
\label{figConfidenceEllipsoidsWidth}}
\end{figure}

No additional multiplicity correction is needed for \( E^{g, A} \), as the type I error guarantee holds for all mean differences jointly. Note that \( E^{g, A}(\vec{R}) \) is a pivotal quantity in the sense that %
\begin{align}
E^{g, A}(\vec{R} - \vec{\varphi}^{0}) := E^{g, A}( \bar{Y}_{1} - \bar{Y}_{2} - \varphi_{1, 2}^{0}, \ldots, \bar{Y}_{1} - \bar{Y}_{K} - \varphi_{1, K}^{0}), 
\end{align}
is a test martingale against all normal \( P \) with mean differences \( \vec{\varphi}^{0} \in \R^{K-1} \), see the discussion under \refEq{eqAnovaModel}. As such, we can invert \( \vec{\varphi} \mapsto E^{g, A}(\vec{r} - \vec{\varphi}) \leq 1/\alpha \) and get confidence ellipsoids with anytime-valid coverage guarantee of level \( 1 - \alpha \) for the mean differences \( \mu_{1} - \mu_{2}, \ldots, \mu_{1} - \mu_{K} \), and by labelling invariance all pairs \( \varphi_{k,l} \). \refThm{thmKConsistency} shows that the information regarding the \( \vec{\varphi} \) is limited when only one arm is sampled: The caption of \refFig{figConfidenceEllipsoidsWidth} provides further details on how the marginal widths of the confidence ellipsoids evolve. %
\subsubsection{Limitations}
The aim is to extend the ability of response-adaptive treatment assignment without loss of error control to more general null models. The reliance on filtrations however makes this non-trivial, even for \( \Pc_{A} \). %
\begin{lemma}[Only powerless test (super)martingales in the data filtration \( \Fc_{n} \)]
\label{lemPowerlessDataFiltrationNormal}
If \( M \) is a test supermartingale of \( \Pc_{A} \) in the data filtration \( \Fc \), then it is also a test supermartingale under every alternative \( \Qf \) such that \( Y_{t} \sim \Nc( \mu_{k_{t}}, \sigma^{2}) \) with \( \mu_{k} \neq \mu_{l} \) for some \( k, l \in [K] \). Hence, \( \Ef_{\Qf} [ M_{\tau} ] \leq 1 \) for every stopping time \( \tau \), and \( \Qf( \exists n \, : \, M_{n} \geq 1/\alpha ) \leq \alpha \): the power does not exceed the level. \( \hfill \diamond \)
\end{lemma}
Hence, a coarsening is necessary. Indeed, \( E^{\vec{\delta}, A} \) is not a test (super)martingale with respect to the data filtration \( \Fc_{n} \); Under \( P \in \Pc_{A} \), with common mean \( \bar{\mu} \), the increment is not conditionally zero-centred, \( W_{n}  \, | \, \Fc_{n-1} \sim \Nc \big ( - \sqrt{\tfrac{n-1}{n}} ( \bar{Y}_{n-1} - \bar{\mu} ), \tfrac{n-1}{n} \sigma^{2} \big ) \). As such, type I error control is not guaranteed if the group \( k \) for time \( t+1 \) depends on the overall mean \( \bar{Y}_{t} \not \in \Fc_{A} \). The coarser filtration, unfortunately, restricts the domain of validity for \( E^{\vec{\delta}, A} \) to normal error laws: 

\begin{thm}[Kagan-Linnik-Rao: If \( E^{\vec{\delta},A} \) is a test (super)martingale relative to \( \Fc_{A} \) for all small \( \vec{\delta} \), then the errors are normal] 
\label{thmForcedNormalErrorsPa} 
Let \( K \geq 2 \), the sequence of labels \( k_{1}, k_{2}, \ldots \) be fixed, and let \( Y_{t} = \bar{\mu} + \epsilon_{t} \) with \( \bar{\mu} \) unknown, \( \Ef_{P}[\epsilon_{t}] = 0 \), and \( \epsilon_{t} \) independent, not necessarily identical. Let \( \tilde{W}_{n+1} := Y_{n+1} - \bar{Y}_{n} = \sqrt{\tfrac{n+1}{n}} W_{n+1} \) be the unscaled prediction error. If at some \( n \geq 3 \) there are \( c > 0 \) and \( \omega^{2} > 0 \) such that either for all \( \lambda \in (0, c) \), or for all \( \lambda \in (-c, 0) \), 
\begin{align}
\label{eqForcedNormal}
\Ef \big [ \exp \big ( \lambda \tilde{W}_{n+1} \big )   \, | \, \Fc_{A, n} \big ] \leq \exp \big ( \tfrac{\lambda^{2}}{2} \omega^{2} \big ), \text{ almost surely}, 
\end{align}
then \( \epsilon_{1}, \ldots, \epsilon_{n} \iidSim \Nc(0, \kappa^{2}) \) and \( \Ef [ e^{\lambda \epsilon_{n+1}}] \leq \exp( \tfrac{\lambda^{2}}{2} ( \omega^{2} - \tfrac{\kappa^{2}}{n}) ) \) for the same \( \lambda \). If the inequality holds for every \( n \geq 3 \) with \( \omega^{2} = \sigma^{2} (n+1)/n \), then \( \epsilon_{t} \iidSim \Nc(0, \kappa^{2}) \) with \( \kappa^{2} \leq \sigma^{2} \) at each \( t \). \( \hfill \diamond \)
\end{thm}

\begin{proof}
\refEq{eqForcedNormal} and \( \Ef[ \tilde{W}_{n+1} ] = 0 \) imply \( \Ef [\tilde{W}_{n+1} \, | \, \Fc_{A, n} ] =0 \). Letting \( \lambda \rightarrow 0 \), and \citep[][Theorem~{5.2.1}]{kagan1973characterization} yields the claim, see \refApp{appForcedNormalErrorsPa}. %
\end{proof}
By \refEq{eqProduct}, \( O_{n+1}^{\vec{\delta}, A} = \exp ( \lambda \tilde{W}_{n+1} - \tfrac{\lambda^{2}}{2} \omega^{2} ) \) with \( \lambda = \tfrac{n}{n+1} ( \bar{\delta}_{n} - \delta_{k_{n+1}} ) / \sigma \) and \( \omega^{2} = \sigma^{2} \tfrac{n+1}{n} \). Condition \refEq{eqForcedNormal} at time \( n \) thus holds if \( E^{t \vec{\delta}, A} \) is a test supermartingale for all \( t \in (0, t_{0}) \) and some \( \vec{\delta} \) with \( \bar{\delta}_{n} \neq \delta_{k_{n+1}} \). A single fixed \( \vec{\delta} \) yields only one value of \( \lambda \) at each \( n \) and is not covered by \refThm{thmForcedNormalErrorsPa}. 

In contrast with the one-sample setting, the type I error guarantee of \( E^{\vec{\delta}, A} \) established under normality does not automatically extend to the broader class of sub-Gaussian errors. Assuming that for a fixed \( g > 0 \) the mixture  \( E^{g,A} \) is a test (super)martingale in \( \Fc_{A} \) is not known to force normal errors. %
It is nonetheless not a \( K \)-sample test (super)martingale of iid Rademacher errors. %
\begin{example}[Rademacher]
\label{exRademacher}
Let \( K=2 \), \( Y_{t} = \epsilon_{t} \) and \( \epsilon_{t} \in \{ -1, 1 \} \) with \( P(\epsilon_{t} = -1) = P(\epsilon_{t} = 1) = 1/2 \), and \( \delta \in \R \). Let \( n=3 \) and labels \( k = (1, 2, 1) \). Then \( x_{2}' \delta = - \tfrac{\delta}{\sqrt{2}}   \), \( x_{3}' \delta = \tfrac{\delta}{\sqrt{6}} \), and \( W_{3} = \sqrt{2/3} (Y_{3} - \tfrac{Y_{1} +Y_{2}}{2}) \). By \refEq{eqProduct} 
\begin{align}
E^{\delta, A}_{3} = O_{3} E^{\delta, A}_{2} , \text{ where } O_{3} = \exp ( \tfrac{\delta}{3} [Y_{3} - \bar{Y}_{2}] - \tfrac{\delta^{2}}{12} ). %
\end{align}
The violating conditioning event is \( \{ Y_{1} = Y_{2} \} \) which occurs with probability 1/2. Then \( Y_{3} - \bar{Y}_{2} \, | \, Y_{1}=Y_{2} \in \{-2, 0, 2 \}  \) with probability \( \{ 1/4, 1/2, 1/4 \} \). Thus, 
\begin{align}
\Ef_{P} [ O_{3} \, | \, Y_{2} - Y_{1} = 0  ] = \tfrac{1}{2} \exp ( - \tfrac{\delta^{2}}{12}) ( 1 + \cosh(\tfrac{2 \delta}{3})) > 1 , \quad \text{for } 0 < | \delta | \leq 4.64 . 
\end{align}
For instance, \( \delta =1 \) yields \( \Ef_{P} [ O_{3} \, | \, Y_{2} - Y_{1} = 0 ]= 1.026 \). Similarly, on \( Y_{1} = Y_{2} \), \refEq{eqGaussMixtureA} with \( g=1 \) yields \( E^{g, A}_{2} = 0.8165 \) and \( \Ef_{P} [ E^{g, A}_{3} \, | \, Y_{1} = Y_{2} ] = 0.8298 > E^{g, A}_{2} \). The violation is subtle: the unconditional expectations show that both \( E^{\delta, A} \) and \( E^{g, A} \) are \( E \)-variables, but the conditional expectations show that they are not test (super)martingales. \( \hfill \diamond \)
\end{example}

\section{Safe anytime-valid ANCOVA: \( \Pc_{B} \) Normal errors with \( \sigma \) unknown and nuisance covariates}
\label{secAncova}
The implication of \refThm{thmForcedNormalErrorsPa} is that for more general errors we have to change the test statistic and the filtration. After presenting the extension of Theorem~{\ref{thmSaviA}--\ref{thmKConsistency}} to the model \( \Pc_{B} \) with normal errors \( \epsilon_{t} \iidSim \Nc(0, \sigma^{2}) \) and \( \sigma \) unknown, we consider the case with nuisance covariates, e.g. \citet{lindon2025anytime}. %

\begin{thm}[Anytime-valid tests of \( \Pc_{B} \) and optimal labelling-invariant Gaussian mixed ANOVA]
\label{thmSaviAnova}
Each \( \vec{\delta} \in \R^{K-1}  \) defines a process \( E^{\vec{\delta}, B}:= ( E^{\vec{\delta}, B}_{t})_{t \in \N} \) that at time \( t=n \) is given by 
\begin{align}
\label{eqKExponentialMartingaleB}
E^{\vec{\delta}, B}_{n} = & e^{- \frac{ n \vec{\delta}' Q \vec{\delta} }{2} }   \big [ \Phi^{\mathrm{even}} + \Phi^{\mathrm{odd}} \big ], \qquad \Phi^{\mathrm{even}} :=  \iFi{\frac{ n-1 }{2}}{\frac{1}{2}}{ \frac{ (n \vec{R}' Q \vec{\delta})^{2} }{2 [n \vec{R}' Q \vec{R} + \cText{ssw} ]  } }, \\
\Phi^{\mathrm{odd}} := & \frac{\Gamma( \frac{ n }{2})} { \Gamma( \frac{n-1}{2} ) } \frac{ \sqrt{2} n \vec{R}' Q \vec{\delta} }{\sqrt{ n \vec{R}' Q \vec{R} + \cText{ssw} }} \iFi{\frac{ n }{2}}{\frac{3}{2}}{ \frac{ (n \vec{R}' Q \vec{\delta})^{2} }{2 [n \vec{R}' Q \vec{R} + \cText{ssw} ]  } }  , 
\end{align}
where \( \cText{ssw} := \sum_{k=1}^{K} \nu_{k} s_{k}^{2} \) with \( \nu_{k} := n_{k} -1, \nu_{k} s_{k}^{2} = \sum_{i=1}^{n_{k}} (Y_{k,i} - \bar{Y}_{k})^{2} \) is known as the within sums-of-squares, and where \( \iFi{a}{c}{z} := \sum_{m=0}^{\infty} \frac{(a)_{m}}{(c)_{m}} \frac{ z^{m}}{m !} \) denotes the confluent hypergeometric function with Pochhammer symbols \( (a)_{m} := \Gamma( a + m) / \Gamma(a) \) for \( c \) not a non-positive integer and \( z \in \R \). 

(i) For any \( \vec{\delta} \in \R^{K-1} \), the process \( E^{\vec{\delta}, B} \) is a test martingale of \( \Pc_{B} \) in the filtration of scaled-differences \( \Fc_{B} := (\Fc_{B, t})_{t \in \N} \) with \( \Fc_{B,1} \) trivial and \( \Fc_{B,n} := \sigma ( \tfrac{Y_{2} - Y_{1}}{ |Y_{2} - Y_{1}|}, \ldots, \tfrac{Y_{n} - Y_{1}}{ |Y_{2} - Y_{1}|} ) \) for \( n \geq 2 \). %
The \textbf{Gaussian mixed} \( E^{g, B} = (E^{g, B}_{t})_{t \in \N}  \) test martingale of \( \Pc_{B} \) in \( \Fc_{B} \) constructed from the same \( \pi(\vec{\delta}) = \Nc_{K-1}(0, g J) \) as before is labelling invariant, thus, yields the same \( e \)-value regardless of the choice of reference group. The \( E \)-variable at time \( n \) is given by 
\begin{align}
E_{n}^{g,B} := & \Big | I + g n J Q \Big | ^{-\tfrac{1}{2}} \left ( \frac{  \cText{ssw} + \vec{R}' n Q   \vec{R} } { \cText{ssw} + \vec{R}' [n Q (I + g n J Q)^{-1} ] \vec{R} }  \right )^{\tfrac{n-1}{2}} , 
\end{align}
which when \( n_{1}, \ldots, n_{K} \geq 1 \) and \( n_{k} \geq 2 \) for at least one \( k \in [K] \) is equivalent to 
\begin{align}
\label{eqGaussMixtureB}
E_{n}^{g,B} = & \big ( \tfrac{K}{2^{K-1}}  | g n Q + \tfrac{2 (K-1)}{K} A | \big )^{-\tfrac{1}{2}} \Bigg ( \frac{  1 + T'T} {1 + T' (I - n Q^{\tfrac{1}{2} \prime }  [ n Q + \tfrac{2 (K-1)}{g K} A]^{-1} Q^{\tfrac{1}{2}}) T}  \Bigg )^{\tfrac{n-1}{2}} , 
\end{align}
where \( T:= \frac{\sqrt{n}}{ \sqrt{\cText{ssw}} } Q^{1/2 \prime } \vec{R}  \) is the \( K \)-sample generalisation of the ordinary \( T \)-statistic. 

(ii) \textbf{Approximate log optimal:} Let \( \Qf \) be a given alternative with \( \vec{\delta} \neq 0 \), then the (approximate) \( \Qf \)-growth-rate optimal \( E^{g, B}(Y^{n}) \) has a factor \( 1+ \tfrac{2}{n} \) in the leading term of \( g \) compared to the case with \( \sigma  \) known:
\begin{align}
\label{eqGOptimalT}
g = \tfrac{2}{K} \vec{\delta} ' A \vec{\delta} \, \big ( 1 + \tfrac{2}{n} \big ) + \tfrac{4}{K n} \Big ( \tr [ A Q^{-1} ] - (K-1) \frac{ \vec{\delta} ' A Q^{-1} A \vec{\delta} }{ \vec{\delta} ' A \vec{\delta} } \Big ) + \Oc(n^{-2}) .
\end{align}

(iii) \textbf{\( K \) to \( K-1 \) sample consistency:}  Let \( Y_{1,i} \iidSim \Nc(\mu_{1}, \sigma^{2}) \) for \( i \in [n_{1}] \), and \( \bar{y}_{2}, \ldots, \bar{y}_{K} \) based on \( n_{2}, \ldots, n_{K} \) fixed. Then \( E^{g, B}(Y^{n_{1}}, \bar{y}_{2}, \ldots, \bar{y}_{K} , \cText{ssw}_{n_{1}}) \) converges in probability to \( \tilde{E}^{g, A}_{n_{2}, \ldots, n_{K}} ( \tfrac{ \mu_{1} - \bar{y}_{2} }{\sigma}, \ldots, \tfrac{ \mu_{1} - \bar{y}_{K} }{\sigma}) \) as \( n_{1} \rightarrow \infty \), where \( \tilde{E}^{g, A} \) is the limit \refEq{eqKConsistencyLimit} in \refThm{thmKConsistency}, thus, with both \( \mu_{1} \) and \( \sigma^{2} \) known. \( \hfill \diamond \)
\end{thm}

\begin{proof}
(i) The martingale claims follows from expressing the statistics of \refEq{eqKExponentialMartingaleB} in polar coordinates and subsequently factorising it into a product form and showing that each factor has conditional expectation one. The form \( E^{g, B}_{n} \) follows from normal-normal conjugacy; its product form is \( E^{g, B}_{n+1} = E^{g, B}_{n} O_{n+1}^{g, B} \): %
\begin{align}
\label{eqAnovaProduct}
O_{n+1}^{g, B} := \sqrt{ \frac{ (1+ \tfrac{1}{n} ) \cText{sst}_{n}}{(1+ \tfrac{1}{n} + \gamma_{n, k_{n+1}} ) D_{n}} \left (  \frac{ 1 + \frac{ (Y_{n+1} - \bar{y}_{n})^{2}}{ \big (1 + \frac{1}{n} \big ) \cText{sst}_{n}}}{1 + \frac{ (Y_{n+1} - \xi_{n, k_{n+1}})^{2}}{ \big ( 1 + \frac{1}{n} + \gamma_{n, k_{n+1}} \big ) D_{n}}} \right )^{n}}
\end{align}
which holds for \( n \geq 2 \); \( E^{g, B}_{2} = 1 \), because with one prediction error \( 2 Q_{2} = \vec{x}_{2} \vec{x}_{2}' \) and \( \cText{sst}_{2} = W_{2}^{2} \), so that \( \cText{sst}_{2} / D_{2} = | G_{2} | = 1 + g \vec{x}_{2}' J \vec{x}_{2} \). The sign of \( W_{2} \) is uninformative under a symmetric prior. Here
\begin{align}
G_{n} := I_{K-1} + g n J Q_{n}, & \quad D_{n} := \cText{ssw}_{n} + \vec{r}_{n}' n Q_{n} G_{n}^{-1} \vec{r}_{n}, \\
\xi_{n, k_{n+1}} := & \bar{y}_{n} + (\vec{q}_{n} - \vec{e}_{k_{n+1}})' (I_{K-1} - G_{n}^{-1}) \vec{r}_{n},  \\\gamma_{n, k_{n+1}} := & g ( \vec{q}_{n} - \vec{e}_{k_{n+1}} ) ' G_{n}^{-1} J ( \vec{q}_{n} - \vec{e}_{k_{n+1}} ), 
\end{align}
While a group is still empty, \( \vec{r}_{n} \) is not defined, but it enters only via \( n Q_{n} \vec{r}_{n} := - L_{n}' H_{n}' H_{n} y^{n} \), because \( n Q_{n} G_{n}^{-1} = (I_{K-1} + g n Q_{n} J)^{-1} n Q_{n} \) and \( I_{K-1} - G_{n}^{-1} = g G_{n}^{-1} J n Q_{n} \). 

(ii) Approximate log optimality is derived by a Taylor approximation with \( n \rightarrow \infty \) so the optimisation equation converges to the solution of \refThm{thmLabellingInvariance} as in \citet{lindon2025anytime}. (iii) The proof of \( K \) to \( K-1 \) consistency is the same as for \refThm{thmKConsistency}. %
\end{proof}

As for \( E^{g,A} \) in \refSec{secImplications}, \refThm{thmSaviAnova} shows that \( E^{g, B} \) leads to labelling free anytime-valid tests and joint confidence sets, even under response-adaptive treatment allocation, but relative to the slightly coarser filtration \( \Fc_{B} \) of differences \( (y_{t} - y_{1})/|y_{2} - y_{1}| \) with the unit of measurement scaled out. 

\subsection{Savi ANCOVA}
The results above extend to the case with nuisance covariates. Let 
\begin{align}
\nonumber
Y_{t} := \mu_{k_{t}} + \beta' \acute{z}_{t} + \epsilon_{t} , \quad \epsilon_{t} \iidSim \Nc(0, \sigma^{2}), \quad \beta \in \R^{p} , 
\end{align}
and write \( z_{t} := (1, \acute{z}_{t}')' \in \R^{p+1} \). We let \( Z_{n} \) be the matrix with rows, \( z_{1}', \ldots, z_{n}' \), and assume that \( Z_{p+1} \) is invertible. In the proof of \refThm{thmSaviA} we used a (lower) Helmert matrix \( H_{n} \in \R^{(n-1) \times n} \) that (sequentially) projects onto the orthoplement of \( \1_{n} \). For the extension with covariates, we project onto the orthoplement of \( Z_{n} \) instead. Let 
\begin{align}
M_{n} := I_{n} - Z_{n} (Z_{n} ' Z_{n})^{-1} Z_{n}' , 
\end{align}
be the projection on the residuals of the least-squares regression on a constant and the covariates. The relevant quantities to state the result are now replaced by projected quantities: \( \cText{sst}_{n} \), \( N := n Q_{n} \) and \( n Q_{n} \vec{R}_{n} \) are replaced by 
\begin{align}
\cText{rss}_{0, n} := Y^{n \prime } M_{n} Y^{n}, \quad N^{Z} := L_{n} ' M_{n} L_{n}, \quad N^{Z} \vec{R}_{n}^{Z} = -L_{n} ' M_{n} Y^{n} ,
\end{align}
respectively, where \( L_{n} \in \R^{n \times (K-1)} \) is the matrix with rows \( \vec{e}_{k_{t}} ' \). The vector of adjusted relative sample sizes is a function of the covariate \( z \): \( \vec{q}_{n}^{Z}(z) := L_{n}' Z_{n} (Z_{n}' Z_{n})^{-1} z \). The prediction \( \bar{Y}_{n} \) for time \( n+1 \) is replaced by \( \hat{\beta}_{n} ' z_{n+1} \), where \( \hat{\beta}_{n} := (Z_{n}'Z_{n})^{-1} Z_{n}' Y^{n} \). The vector of adjusted mean differences, the least-squares estimate \( \vec{R}_{n}^{Z} := - (N^{Z})^{-1} L_{n} ' M_{n} Y^{n} \in \R^{K-1} \) of \( \vec{\varphi} \) in the model \refEq{eqAncovaModel}, is well defined when \( N^{Z} \) is invertible. Though, it does not matter, as it appears as \( N^{Z} \vec{R}_{n}^{Z} \) in the results, which exists for all \( n \geq p+1 \). The adjusted filtration denoted by \( \Fc_{B}^{Z} \) is trivial when \( t \in [1:p+1] \) and when \( t \in [p+2:n] \), for \( n \geq p+2 \), generated by \( \Fc_{B, n}^{Z} := \sigma( \{ V_{t}/ | V_{p+2}| \}_{t \in [p+2:n]}) \), where \( V_{t} := Y_{t} - z_{t} ' Z_{p+1}^{-1} Y^{p+1} \). 

\begin{thm}[Anytime-valid tests of \( \Pc_{B}^{Z} \) and optimal labelling-invariant Gaussian mixed ANCOVA] 
\label{thmSaviAncova}
Let \( E^{g,B,Z} := ( E^{g,B,Z}_{t})_{t \in \N} \) be the Gaussian mixed process based on \( \pi(\vec{\delta}) = \Nc_{K-1}(0, gJ) \), that is, \( E^{g, B,Z}_{n} := 1 \) for \( n \leq p+1 \), and for \( n \geq p+2 \) 
\begin{align}
\label{eqAncova}
E_{n}^{g,B, Z} := & \Big | G_{n}^{Z} \Big | ^{-\tfrac{1}{2}} \left ( \frac{  \cText{rss}_{0,n}   } { \cText{rss}_{0,n}  - g \vec{R}_{n}^{Z \prime } N^{Z} (G_{n}^{Z})^{-1} J N^{Z} \vec{R}_{n}^{Z}}  \right )^{\tfrac{n - p - 1}{2}} , 
\end{align}
where \( G_{n}^{Z} := I_{K-1} + g  J N^{Z} \). For any \(  g > 0 \) this \( E_{n}^{g,B, Z} \) (i) defines a labelling invariant test martingale with respect to \( \Fc_{B}^{Z} \), (ii) is approximate \( \Qf \) growth-rate optimal with 
\begin{align}
\label{eqGOptimalAncova}
g & = \tfrac{2}{K} \vec{\delta}' A \vec{\delta} \, \big( 1 + \tfrac{2}{n-p} \big) +  \tfrac{4}{K} \Big( \tr\big[ A (N^{Z})^{-1} \big] - (K-1) \tfrac{ \vec{\delta}' A (N^{Z})^{-1} A \vec{\delta} }{ \vec{\delta}' A \vec{\delta} } \Big) + \Oc(n^{-2})
\end{align}
and (iii) \( K \) to \( K-1 \) sample consistent. \( \hfill \diamond \)
\end{thm}

\begin{proof}
Redoing \refThm{thmSaviA} with the generalised Helmert matrix followed by the same generalisation steps of \refThm{thmSaviAnova}. For \( n \geq p+2 \) we have the product form \( E_{n+1}^{g,B, Z} = O_{n+1}^{g, B, Z} E_{n}^{g,B, Z} \), where 
\begin{align}
\label{eqAncovaProduct}
O_{n+1}^{g, B, Z} := \sqrt{ \frac{ (1+ \varsigma_{n+1} ) \cText{rss}_{0, n}}{(1+ \varsigma_{n+1} + \gamma^{Z}_{n, k_{n+1}} ) D_{n}^{Z}} \left (  \frac{ 1 + \frac{ (Y_{n+1} - \hat{y}^{Z}_{n, 0})^{2}}{ \big (1 + \varsigma_{n+1} \big ) \cText{rss}_{0, n}}}{1 + \frac{ (Y_{n+1} - \xi^{Z}_{n, k_{n+1}})^{2}}{ \big ( 1 + \varsigma_{n+1} + \gamma^{Z}_{n, k_{n+1}} \big ) D_{n}^{Z}}} \right )^{n-p}}
\end{align}
where \( D_{n}^{Z} :=\cText{rss}_{0,n}  - g \vec{R}_{n}^{Z \prime } N^{Z} (G_{n}^{Z})^{-1} J N^{Z} \vec{R}_{n}^{Z} \), and the posterior mean under the null and the \( Z \)-adjusted estimate of \( \vec{\varphi} \) are 
\begin{align}
\hat{y}_{n, 0}^{Z} := z_{n+1}' (Z_{n} ' Z_{n})^{-1} Z_{n} ' y^{n}, \quad \vec{\varphi}^{Z}_{n} := g (G^{Z}_{n})^{-1} J N^{Z} \vec{R}_{n}^{Z} , 
\end{align}
and the posterior mean and variance of the \( k_{n+1} \)th group are 
\begin{align}
\nonumber
\xi^{Z}_{n,k_{n+1}} := & \hat{y}_{n, 0}^{Z} + (\vec{q}_{n}^{Z} - \vec{e}_{k_{n+1}}) ' \vec{\varphi}^{Z}_{n},  \gamma^{Z}_{n, k_{n+1}} :=  g (\vec{q}_{n}^{Z} - \vec{e}_{k_{n+1}}) ' (G_{n}^{Z})^{-1} J (\vec{q}_{n}^{Z} - \vec{e}_{k_{n+1}}) , 
\end{align}
where \( \vec{q}_{n}^{Z} := \vec{q}_{n}^{Z}(z_{n+1}) \) and \( \varsigma_{n+1} := z_{n+1}' (Z_{n}'Z_{n})^{-1}z_{n+1} \) replaces \( \tfrac{1}{n} \) in \refEq{eqAnovaProduct}. 
\end{proof}
The product form \refEq{eqAncovaProduct} shows that we can also safely response-adaptively choose the covariates for inference regarding the mean differences. 

When \( \sigma \) is known, the same projections yield the \( \Pc_{A} \) analogue of \refEq{eqAncova}, that is, for \( n \geq p+2 \)
\begin{align}
E_{n}^{g,A, Z} := \Big | G^{Z}_{n} \Big |^{-\tfrac{1}{2}} \exp \Big ( \tfrac{g}{2 \sigma^{2}} \vec{R}_{n}^{Z \prime } N^{Z} (G_{n}^{Z})^{-1} J N^{Z} \vec{R}_{n}^{Z} \Big ) , 
\end{align}
which is a test martingale in the filtration generated by the unscaled \( V_{t} \), \( t \geq p+2 \). 

\section{Discussion}
\label{secConclusion}

\begin{thm}[Zinger: \( E^{\vec{\delta}, B} \) being a test (super)martingale relative to \( \Fc_{B} \) forces normal errors] 
\label{thmForcedNormalErrorsPb} 
Let \( K \geq 3 \), \( Y_{t} = \bar{\mu} + \sigma \epsilon_{t} \) with \( \bar{\mu} \) and \( \sigma  \) unknown, and \( \epsilon_{t} \iidSim f \) where \( f \) is an unspecified density. Let the sequence of labels \( k_{1}, k_{2}, \ldots \) be fixed and assume that the first three observations come from three different groups. If for some \( N \geq 6 \), every \( \vec{\delta} \in \R^{K-1} \) and every \( n \in [2 : N-1] \) %
\begin{align}
\label{eqZinger0}
\Ef_{P} [ E^{\vec{\delta}, B}_{n+1}  \, | \, \Fc_{B, n} ] \leq E^{\vec{\delta}, B}_{n} , 
\end{align}
almost surely, then the errors \( \epsilon_{t} \) are normally distributed. \( \hfill \diamond \)
\end{thm}

\begin{proof}
\refApp{appForcedNormalErrorsPb} first uses the fact that \refEq{eqZinger0} with equality is equivalent to a moment generating function (mgf) condition on the statistic \( \theta_{n} := \tan^{-1}( W_{n+1} / \| W^{n} \|) \), see \refFig{figAngle} and \refApp{appThmSaviAnova}, where \( W^{n} := H_{n} Y^{n} \) as derived in \refLem{lemHelmertMatrix}. The \( K \geq 3 \) condition is used to show that the conditional distribution of \( \theta_{n} \) given \( \Fc_{B, n} \) under \( \epsilon_{t} \iidSim f \) is the same as under \( \epsilon_{t} \iidSim \Nc(0, 1) \). By induction over \( n \in [2:N-1] \) this makes the direction \( W^{N} / \| W^{N} \| \) uniformly distributed on the unit sphere. The \( N \geq 6 \) condition is used to conclude from the uniform direction that the errors are normal, \refThm{thmZinger}, Section~{13.5} of \citealp{kagan1973characterization}. %
Another lemma shows because the data can be represented on the sphere, an inequality in \refEq{eqZinger0} for all \( \vec{\delta} \) becomes an equality. 
\end{proof}

The discussion begins with another cautionary note, as \refThm{thmForcedNormalErrorsPb} implies that for \( K \geq 3 \) and regularity conditions, \( E^{\vec{\delta}, B} \) can only be a test supermartingale for normal errors. This theorem parallels \refThm{thmForcedNormalErrorsPa} with \refEx{exRademacher} as an explicit example. Despite these negative results, a simulation using Rademacher distributions show that both \( E^{\vec{\delta}, A} \) and \( E^{g, A} \) hardly break Ville's inequality. %
One way to close this gap is by extending the framework from test (super)martingales to the more general class of \( E \)-processes. Another path worth exploring is further adjusting the test statistics and filtrations according to the assumed class of errors. Our preliminary results show promise and an extension of this work is expected soon. 

\begin{acks}[Acknowledgments]
AL would like to express his sincere gratitude to Henk Pijls for his insights on matrix calculus, Michael Lindon for helpful discussions, and Hien Nguyen for spotting errors in an earlier draft. 
\end{acks}

\begin{funding} 
The contribution of Alexander Ly to this publication is part of the project ``Increasing Scientific Efficiency with Sequential Methods'' with file number VI.Veni.211G.040 of the NWO Talent Programme Veni, which is (partly) financed by the Dutch Research Council (NWO) under the grant \url{https://doi.org/10.61686/SBVXT25071}. It is also partially supported by the PROACT EU-Response consortium, which received funding from the European Union's Horizon Europe research and innovation programme under grant agreement No 101156304. Views and opinions expressed are those of the author(s) only and do not necessarily reflect those of the European Union or the Health and Digital Executive Agency. Neither the European Union nor the granting authority can be held responsible for them. 
\end{funding}

\section*{Competing interests} All other authors declare no competing interests.

\newpage

\bibliographystyle{apalike}
\bibliography{Alexander}

\newpage

\appendix

 \section{Proofs for \( \Pc_{A} \): Normal errors with known \( \sigma \)}
\subsection{Proof of \refThm{thmSaviA}}
\label{appthmSaviA}
We use a Helmert matrix to convert \( \vec{\delta}, \vec{R} \in \R^{K-1} \) into sums of deviations from their respective running means across time. Let \( L_{n} \in \R^{n \times K-1} \) be the matrix formed by rows \( \vec{e}_{k_{t}}' \) for \( t \in [n] \). By independence and normality, the likelihood parametrised in terms of \( \mu_{k_{t}} = \mu_{1} - \vec{e}_{k_{t}}' \vec{\varphi} \) at \( t=n \) is
\begin{align}
p(y^{n} \, | \, \mu_{1}, \varphi, \sigma) = (2 \pi \sigma^{2})^{- \tfrac{n}{2}} \exp( - \tfrac{1}{2 \sigma^{2}} U^{2} ), \quad U:=\| y^{n} - \mu_{1} \1_{n} + L_{n} \vec{\varphi} \| . 
\end{align}
We also have \( U = \| \breve{H}_{n} (y^{n} - \mu_{1} \1_{n} + L_{n} \vec{\varphi}) \| \) for any \( \breve{H}_{n} \in \R^{n \times n} \) such that \( \breve{H}_{n}' \breve{H}_{n} = I_{n} \in \R^{n \times n } \) is the identity matrix. For \( \breve{H}_{n} \) we take the Helmert matrix (\refLem{lemHelmertMatrix}), which can be constructed by Gram-Schmidt orthonormalisation of \( \1_{n}, \breve{e}_{2}, \ldots, \breve{e}_{n} \in \R^{n} \). We write \( H_{n} \in \R^{(n-1) \times n} \) for \( \breve{H}_{n} \) with the first row removed. This yields 
\begin{align}
\breve{H}_{n} (y^{n} - \mu_{1} \1_{n} + L_{n} \vec{\varphi}) = %
\begin{pmatrix}
\sqrt{n} ( \bar{Y}_{n} - \mu_{1} + \vec{q} ' \vec{\varphi} ) \\
W^{n} - X_{n} \vec{\varphi}
\end{pmatrix}
,
\end{align}
where \( H_{n} y^{n} =: W^{n} = (W_{2}, \ldots, W_{n}) \in \R^{n-1} \) such that 
\begin{align}
\nonumber
W_{t} := \sqrt{\tfrac{t-1}{t}} ( Y_{t} - \bar{Y}_{t-1}) \in \R \text{ and } \vec{x}_{t} := \sqrt{\tfrac{t-1}{t}} ( \vec{q}_{t-1} - \vec{e}_{k_{t}}) \in \R^{K-1} , \text{ for } t =2,3, \ldots
\end{align}
and \( X_{n} = - H_{n} L_{n} \in \R^{(n-1) \times (K-1)} \) are the rows \( \vec{x}_{2}', \ldots, \vec{x}_{n}' \). Hence, 
\begin{align}
p(y \, | \, \mu_{1}, \vec{\varphi}, \sigma) = (2 \pi \sigma^{2})^{-\tfrac{n}{2}} e^{- \tfrac{n}{2 \sigma^{2}} U_{1}^{2}} \exp( - \tfrac{1}{2 \sigma^{2}} \| W^{n} - X_{n} \vec{\varphi} \|^{2}) ,
\end{align}
where \( U_{1} := \bar{Y}_{n} - \mu_{1} + \vec{q}^{n \prime } \vec{\varphi} \). Our main focus is on the last term. Recall that 
\begin{align}
U_{2}^{2} := & \| W^{n} - X_{n} \vec{\varphi} \|^{2} %
= \| H_{n} Y^{n} \|^{2} - 2 \la -H_{n} L_{n} \vec{\varphi}, H_{n} Y^{n} \ra + \| H_{n} L_{n} \vec{\varphi}\|^{2}
\end{align}
and we will show that 
\begin{align}
U_{2}^{2} = \cText{ssw}_{n} + \vec{R}' nQ \vec{R} - 2 \vec{R}' n Q \vec{\varphi} + \vec{\varphi}' n Q \vec{\varphi} = \cText{ssw}_{n} + (\vec{R} - \vec{\varphi})' nQ (\vec{R} - \vec{\varphi}) . 
\end{align}
By \refLem{lemHelmertMatrix} (c) we express \( U_{2}^{2} \) as a function of \( \vec{R} \), \( n Q \), and \( \vec{\varphi} \). In particular, 
\begin{align}
\label{eqSst}
\| H_{n} Y^{n} \|^{2} = & \sum_{t \leq n} (Y_{t} - \bar{Y}_{n})^{2} =: \cText{sst}_{n} = \cText{ssw}_{n} + \vec{R}' n Q \vec{R} \\
 L_{n}' H_{n}' H_{n} L_{n}   = &  \sum_{t \leq n} ( \vec{e}_{k_{t}} - \vec{q}_{n}) ( \vec{e}_{k_{t}} - \vec{q}_{n})' = n [\diag(\vec{q}) - \vec{q} \vec{q}'] = n Q , 
\end{align}
hence, \( \| H_{n} L_{n} \vec{\varphi} \|^{2} = \vec{\varphi}' n Q \vec{\varphi} \), where \( \cText{sst}_{n} \) is known as the total sums of squares that sums the within \( \cText{ssw}_{n} \) and the between sums of squares \( \cText{ssb}_{n} \), where 
\begin{align}
\cText{ssb}_{n} := & \sum_{k=1}^{K} n_{k} (\bar{Y}_{k} - \bar{Y})^{2} = n q_{1} ( \vec{q}' \vec{R})^{2} + n \sum_{k=2}^{K} q_{k} ( [\bar{Y}_{1} - \bar{Y}_{k}] - \vec{q}' \vec{R})^{2} \\
= & n \Big ( \sum_{k=2}^{K} q_{k} [\bar{Y}_{1} - \bar{Y}_{k}]^{2} - (\vec{q} ' \vec{R})^{2} \Big ) = \vec{R}' n [ \diag(\vec{q}) - \vec{q} \vec{q}' ] \vec{R} = \vec{R} ' n Q \vec{R}, 
\end{align}
since \( \bar{Y} = \bar{Y}_{1} - \vec{q}' \vec{R} \) and \( q_{1} = 1 - \sum_{k=2}^{K} q_{k} \). For the cross term, we consider the entry of \( - L_{n} ' H_{n} ' H_{n} Y^{n} = n Q \vec{R} \in \R^{K-1} \) associated with group \( k \in [2:K] \) which is %
\begin{align}
- \sum_{t \leq n} \ind{k_{t} = k} (Y_{t} - \bar{Y}) = & - n_{k} (\bar{Y}_{k} - \bar{Y}) = - n_{k} ( \bar{Y}_{k} - (\bar{Y}_{1} - \vec{q}' \vec{R}) ) \\
= & n_{k} ( [ \bar{Y}_{1} - \bar{Y}_{k}] - \vec{q} ' \vec{R}) .
\end{align}
Equality of the cross terms follows since \( Q = \diag(\vec{q}) - \vec{q} \vec{q} '  \), thus, the entry of \( n Q \vec{R} \) associated with group \( k \in [2 :K] \) is \( n q_{k} ( [\bar{Y}_{1} - \bar{Y}_{k}]  - \vec{q}' \vec{R}) \). Hence, 
\begin{align}
\label{eqKSampleLikelihood}
p(y \, | \, \mu_{1}, \vec{\varphi}, \sigma) = (2 \pi \sigma^{2})^{-\tfrac{n}{2}} e^{- \tfrac{n U_{1}^{2}}{2 \sigma^{2}} } \exp \Big ( - \tfrac{1}{2 \sigma^{2}} \| W^{n} - X_{n} \vec{\varphi} \|^{2} \Big ) . 
\end{align}
The filtration of interest is generated by \( \sigma(Y_{t} - Y_{1}  \, : \, t \geq 2)  \). Since \( W_{t} = \sqrt{\tfrac{t-1}{t}} \big ( [Y_{t} - Y_{1}] - \tfrac{1}{t-1} \sum_{s < t} [Y_{s} - Y_{1}] \big ) \) for \( t \in [2:n] \) is a triangular linear map of \( (Y_{2} - Y_{1}, \ldots, Y_{n} - Y_{1}) \) with nonzero diagonal, thus, invertible, we have \( \sigma(W_{2}, \ldots, W_{n}) = \sigma(Y_{2} - Y_{1}, \ldots, Y_{n} - Y_{1}) \). This filtration forgets about \( \bar{Y} \), which amounts to a marginalisation. The resulting marginal likelihood/the density of \( w^{n} = H_{n} y^{n} \) is
\begin{align}
\label{eqKSampleLikelihoodMarginal}
p(w^{n} \, | \, \vec{\varphi}, \sigma) = & 
(2 \pi \sigma^{2})^{-\tfrac{n-1}{2}} \exp \Big ( - \tfrac{1}{2 \sigma^{2}} \| W^{n} - X_{n} \vec{\varphi} \|^{2}  \Big ) .
\end{align}
The product form of \( E^{\vec{\delta}, A} \) is exactly \( p(w^{n} \, | \, \vec{\varphi}, \sigma) / p(w^{n} \, | \, \sigma) \), where the denominator sets \( \vec{\varphi} = 0 \) resulting in the assertion \refEq{eqKExponentialMartingale}. For \( t \geq 2  \), the likelihood ratio in Helmert form in terms of \( \vec{\delta} := \vec{\varphi}/\sigma \) is %
\begin{align}
E^{\vec{\delta}, A}_{n} = & \exp \Big ( \sum_{t \leq n } \vec{x}_{t} ' \vec{\delta} \tfrac{w_{t}}{\sigma} - \tfrac{1}{2}  (\vec{x}_{t} ' \vec{\delta})^{2} \Big ) \\
= & \exp \Big ( \sum_{t \leq n} \sqrt{ \tfrac{t-1}{t}} ( \bar{\delta}_{t-1} - \delta_{k_{t}}) \tfrac{w_{t}}{\sigma} - \tfrac{1}{2} \tfrac{ t - 1}{t} ( \bar{\delta}_{t-1} - \delta_{k_{t}})^{2} \Big ) , \\
= & E^{\vec{\delta}, A}_{n-1} O_{n}^{\vec{\delta}, A},  O_{n}^{\vec{\delta}, A} :=\exp \Big ( \sqrt{ \tfrac{ n - 1}{n}} ( \bar{\delta}_{n-1} - \delta_{k_{n}}) \tfrac{ w_{n}}{\sigma} - \tfrac{n-1}{2 n} ( \bar{\delta}_{n-1} - \delta_{k_{n}})^{2} \Big ) . 
\end{align}
The martingale property follows from \refLem{lemHelmertMatrix} (c), as it implies that \( \tfrac{1}{\sigma} W^{n} \sim \Nc_{n-1}( X_{n} \vec{\delta}, I_{n-1}) \). Thus, under the null, \( \vec{\delta} = 0 \), \( \tfrac{1}{\sigma} W_{n} \) is standard normal for every \( \mu_{1} \in \R \) and independent of \( \Fc_{A, n-1} = \sigma(W^{n-1}) \), hence, \( \Ef_{P} [ O_{n}^{\vec{\delta}, A} \, | \, \Fc_{A, n-1} ] =1 \).  \( \hfill \qed \)

\begin{lemma}[The Helmert matrix]
\label{lemHelmertMatrix}
Let \( \breve{H}_{n} \in \R^{n \times n} \) with first row \( \1_{n}' /\sqrt{n} \). The \( t \)-th row, for \( t \in [2:n] \), has \( t-1 \) times \( - \sqrt{\tfrac{1}{t(t-1)}} \), a \( \sqrt{\tfrac{t-1}{t}} \) in the \( t \)-th entry, and all zeroes in the remaining entries: 
\begin{align}
(- \sqrt{\tfrac{1}{t(t-1)}}, \ldots, - \sqrt{\tfrac{1}{t(t-1)}}, \sqrt{\tfrac{t-1}{t}}, 0, \ldots, 0).
\end{align}
We write \( H_{n} \in \R^{(n-1) \times n} \) for \( \breve{H}_{n} \) without its first row, then: 

\noindent \textbf{(a)} Orthonormality: \( \breve{H}_{n} \breve{H}_{n}' = \breve{H}_{n}' \breve{H}_{n} = I_{n} \), 

\noindent \textbf{(b)} for all \( \breve{a} \in \R^{n} \): \( (\breve{H}_{n} \breve{a})_{1} = \sqrt{n} \bar{a}_{n} \), \( (\breve{H}_{n} \breve{a})_{t} = \sqrt{ \tfrac{t-1}{t}} (a_{t} - \bar{a}_{t-1}) \) for \( t \in [2:n] \), 

\noindent \textbf{(c)} \( H_{n} H_{n}' = I_{n-1} \), and \( H_{n}' H_{n} = I_{n} - \tfrac{1}{n} \1_{n} \1_{n}' \) is the centring matrix, that is, 
\begin{align}
\la H_{n} \breve{a}, H_{n} \breve{b} \ra = \sum_{t \leq n} ( a_{t} - \bar{a}_{n}) ( b_{t} - \bar{b}_{n}) .
\end{align}
The assertions result from direct computations. \( \hfill \diamond \)
\end{lemma}

\subsection{Proof of \refThm{thmLabellingInvariance}}
\label{appThmLabellingInvariance}
The form of \( E^{\vec{\delta}, A}_{n} \) suggests a Gaussian prior \( \vec{\delta} \sim \Nc(0, \Omega^{-1}) \). For \( \mu_{1} - \mu_{k} \) to have the same distribution for all \( k \in [2:K] \), it makes sense for \( \diag \Omega^{-1} \) to be constant, say, \( g > 0 \). Since \( \mu_{k} - \mu_{l} = [\mu_{1} - \mu_{l}] - [\mu_{1} - \mu_{k}] \) we see that \( \var(\mu_{k} - \mu_{l}) = g + g - 2 \rho |g| \), which suggests setting \( \rho = 1/2 \). Hence, the choice \( \Omega^{-1} := g J \). 

We simplify by assuming \( \sigma=1 \) and write \( N:= n Q \), and \( d:= K-1 \). The Gaussian mixture \( E^{g, A}_{n} \) is a direct result of the multivariate Gaussian integral: %
\begin{align}
E^{g, A}_{n} := & (2 \pi)^{- \tfrac{d}{2}} |\Omega|^{\tfrac{1}{2}} \int e^{- \tfrac{1}{2} U(\vec{\delta})} \der \vec{\delta}, \quad U(\vec{\delta}) := \vec{\delta}' ( N + \Omega) \vec{\delta} - \vec{\delta}' N \vec{R} - \vec{R}' N \vec{\delta} 
\end{align}
The idea is to complete the squares with a properly chosen matrix \( B \) such that %
\begin{align}
U(\vec{\delta}) = (\vec{\delta} - B \vec{R})' (N+ \Omega) (\vec{\delta} - B \vec{R})  - (B \vec{R})' (N+ \Omega) B \vec{R}. 
\end{align}
This is true if \( \vec{\delta}' N \vec{R} = \vec{\delta}' (N +\Omega) B \vec{R} \), thus, \( B := (N +\Omega)^{-1} N \). The Gaussian integral yields 
\begin{align}
\label{eqGaussianMixture}
E^{g, A}_{n} = \Big ( \frac{ |\Omega|}{|N+\Omega |} \Big )^{\tfrac{1}{2}} \exp( \tfrac{1}{2} \vec{R}' N ( N + \Omega)^{-1} N \vec{R}) .
\end{align}
The ratio of determinant can be simplified as \( \tfrac{ |\Omega|}{|N+\Omega |} \) is equal to 
\begin{align}
| I_{K-1} + g J N |^{-1} = \Big ( |J| \, | g N + J^{-1} | \Big )^{-1} = \Big ( \tfrac{K}{2^{K-1}}  | g N + \tfrac{2(K-1)}{K} A | \Big )^{-1} , 
\end{align}
since \( | J | = \tfrac{K}{2^{K-1}} \). Matching \( \vec{Z} \) in \refEq{eqGaussianMixture} yields the result \refEq{eqGaussMixtureA}. \( \hfill \qed \)

\begin{lemma}
A perhaps computationally interesting form of \refEq{eqGaussianMixture} is: 
\begin{align}
\label{eqZGaussianMixCompEasy1}
| I + g J N|^{-\tfrac{1}{2}} \exp( \tfrac{g}{2} (\tfrac{\vec{R}}{\sigma}) ' N ( I + g J N)^{-1} J N \tfrac{\vec{R}}{\sigma}) 
\end{align}
\end{lemma}

\begin{proof}
The derivation of the ratio of the determinants is due to using the inverse operator twice: %
%
%
%
\begin{align}
\tfrac{ |\Omega|}{|N+\Omega |} = | (N+\Omega)^{-1} \Omega| = | \Omega^{-1} (N+\Omega) |^{-1} = | I + \Omega^{-1} N  |^{-1} . 
\end{align}
Using the inverse operator twice again shows
\begin{align}
N ( N + \Omega)^{-1} N & = (N^{-1} ( N + \Omega) N^{-1})^{-1} = ( N^{-1} \Omega ( \Omega^{-1} N + I) N^{-1})^{-1} \\
& = N (I + \Omega^{-1} N )^{-1} \Omega^{-1} N
\end{align}
and the definition of \( \Omega^{-1} = g J \) yields the result. 
\end{proof}

\subsubsection{Proof of \refThm{thmLabellingInvariance}: Labelling invariance} 
\label{appLabelInvarianceZ}
The following identities
\begin{align}
\tilde{Q} = C' Q C \in \R^{K \times K}, J = \tfrac{1}{2} C C',  \text{ and } \vec{R} = C \tilde{Y}, 
\end{align}
where \( C = (\1_{K-1}, - I_{K-1}) \) given in \refEq{eqKToKMinusOneProjection} imply %
\begin{align}
E^{g, A}(Y^{n}) = | I_{K} + \tfrac{ gn}{2} \tilde{Q} |^{-\tfrac{1}{2}} \exp \Big ( \tfrac{ g n^{2} }{4} \tilde{Y} ' \tilde{Q} [ I_{K} + \tfrac{ gn}{2} \tilde{Q} ]^{-1} \tilde{Q} \tilde{Y} \Big ) , 
\end{align}
from which we conclude that \( E^{g, A}(Y^{n}) \) is labelling invariant, and in particular, reference group invariant. 

\begin{proof}
Sylvester's theorem applied to the determinant of \refEq{eqZGaussianMixCompEasy1} yields 
\begin{align}
| I_{K-1} + g n J Q | = | I_{K-1} + \tfrac{gn}{2} C C' Q | = | I_{K} + \tfrac{ gn}{2} C' Q C | = | I_{K} + \tfrac{ gn}{2} \tilde{Q} | . 
\end{align}
For the quadratic term we have \( [g n Q + J^{-1} ]^{-1} = J [ I_{K-1} + g n Q J]^{-1}  \): 
\begin{align}
\vec{R} ' Q [ g n Q + J^{-1} ]^{-1} Q \vec{R} = & \tfrac{1}{2} \tilde{Y} ' C ' Q C C ' [ I_{K-1} + \tfrac{gn}{2} Q C C']^{-1} Q C \tilde{Y} \\
= & \tfrac{1}{2} \tilde{Y} ' C ' Q C  [ I_{K} + \tfrac{gn}{2} C' Q C ]^{-1} C' Q C \tilde{Y} \\
= & \tfrac{1}{2} \tilde{Y} ' \tilde{Q}  [ I_{K} + \tfrac{gn}{2} \tilde{Q} ]^{-1} \tilde{Q} \tilde{Y} .
\end{align}
Let \( P \in \R^{K \times K} \) be a permutation matrix, thus, have the property \( P ' P = I_{K} \). We consider \( \tilde{Y} \mapsto  P \tilde{Y} \), \( \tilde{q} \mapsto P \tilde{q} \), \( \tilde{Q} \mapsto \diag( P \tilde{q}) - P \tilde{q} \tilde{q}' P' = P \tilde{Q} P ' \). Note that \( I_{K} + \tfrac{ gn}{2} P \tilde{Q} P ' = P [ I_{K} + \tfrac{ gn}{2}  \tilde{Q} ] P ' \). Hence, 
\begin{align}
| I_{K} + \tfrac{ gn}{2} P \tilde{Q} P ' | & = | I_{K} + \tfrac{ gn}{2}  \tilde{Q} | \\
(P \tilde{Y})' P \tilde{Q} P ' [ P ( I_{K} + \tfrac{ gn}{2} \tilde{Q}) P' ]^{-1} P \tilde{Q} P ' P \tilde{Y} & = \tilde{Y}' \tilde{Q} [I_{K} + \tfrac{ gn}{2}  \tilde{Q}]^{-1} \tilde{Q} \tilde{Y} ,
\end{align}
and the result follows. 
\end{proof}

\subsubsection{Proof of \refThm{thmLabellingInvariance}: Optimal Gaussian mixture} 
\label{appOptimalGZ}
Let \( \Qf \) be a given alternative with \( \vec{\delta} \neq 0 \). The expected logarithmic growth rate under \( \Qf \) is 
\begin{align}
\label{eqMaximinCriterion}
\Ef_{\Qf} [ \log E^{g, A} ] = & -\tfrac{1}{2} \log ( \tfrac{K}{2^{K-1}} | g N + v A | ) + \tfrac{g n}{2} \tr [ (g N + v A)^{-1}  (Q+ N \delta \delta' Q) ] ,
\end{align}
where \( v := 2(K-1) /K \), \( N:= n Q \). The goal is to find the \( g >0 \) that maximises \refEq{eqMaximinCriterion}. %
Denote \( M \) for the derivative of \refEq{eqMaximinCriterion} with respect to \( g \), then \( M= (M_{1} - M_{2})/2 \), where 
\begin{align}
M_{1} := & \tfrac{ \partial }{ \partial g} g n \tr [ (g N+ v A)^{-1}  (Q + N \delta \delta ' Q) ] \\
M_{2} := & \tfrac{ \partial }{ \partial g}  \log ( \tfrac{K}{2^{K-1}} \det [g N+ v A]) 
\end{align}
The chain rule and Jacobi's formula imply
\begin{align}
M_{1} = & n \tr [ ( g N+ v A)^{-1} (Q + N \delta \delta ' Q) ] \\
- & n^{2} g \tr [ ( g N+ v A)^{-1} Q ( g N+ v A)^{-1} (Q + N \delta \delta ' Q) ] \\
M_{2} = & n  \tr [ ( g N+ v A)^{-1} Q ]
\end{align}
Hence, 
\begin{align}
2 M = &  \tr [ ( g N+ v A)^{-1} (N \delta \delta ' N) ] \\
- &   \tr [  ( g N+ v A)^{-1} \underbrace{g N ( g N+ v A)^{-1} (N + N \delta \delta ' N)}_{M_{3}} ] 
\end{align}
We simply \( M_{3} \) using Woodbury's identity for inverses as follows:
\begin{align}
M_{3} = & g N \Big ( (gN)^{-1} - (gN)^{-1} ( gN(vA)^{-1} + I)^{-1} \Big ) (N + N \delta \delta ' N), \\
= & \Big ( I - ( gN(vA)^{-1} + I)^{-1} \Big ) (N + N \delta \delta ' N) , \\
= & N + N \delta \delta ' N - ( gN(vA)^{-1} + I)^{-1} ( N + N \delta \delta ' N) .
\end{align}
Hence, \( 2 M = \tr [ ( g N+ v A)^{-1} \tilde{M}] \), where \( \tilde{M} := N \delta \delta ' N - M_{3} \), thus,
\begin{align}
\tilde{M} = & -N + (g N (vA)^{-1}+I)^{-1} (N + N \delta \delta ' N) \\
= & (g N (vA)^{-1}+I)^{-1} \Big ( - (g N (vA)^{-1}+I) N + N+ N \delta \delta ' N \Big ) \\
= & (g N (vA)^{-1}+I)^{-1} \Big (N \delta \delta ' N - g N (vA)^{-1} N \Big ).
\end{align}
In sum, the derivations and the cyclic property of the trace show that \( 2 M \), can be factorised as
\begin{align}
\label{eqGaussOptimalFactorisation1}
2 M = \tr [ (gN(vA)^{-1} +I)^{-1} N (\delta \delta ' - g ( v A)^{-1}) N (gN + v A)^{-1} ] .
\end{align}
To simplify \refEq{eqGaussOptimalFactorisation1} further, let \( C:= v A N^{-1} = \tfrac{1}{n} v A Q^{-1} \) and note that 
\begin{align}
( g N (v A)^{-1} + I)^{-1} = v A ( gN + vA)^{-1}, (g N + vA)^{-1} N = (g I + C')^{-1} \\
N (g N + vA)^{-1} = ( g I + C)^{-1}, 
\end{align}
and \( v A ( g I + C ')^{-1} = (g I + C)^{-1} v A \). Substituting these identities into \refEq{eqGaussOptimalFactorisation1} and using the cyclic property of the trace yields 
\begin{align}
2 M = & \tr [ vA ( g I + C')^{-1} ( \delta \delta' - g (vA)^{-1}) ( g I + C)^{-1} ] \\
= & v \delta' ( g I + C)^{-2} A \delta - g \tr [ (g I + C)^{-2} ] . 
\end{align}
The optimal \( g \) is a zero of \( 2 M \), that is, it solves the exact first-order condition
\begin{align}
\label{eqGaussOptimalFactorisation2}
v \delta ' (g I + C)^{-2} A \delta = g \tr [ ( g I + C)^{-2} ] .
\end{align}
This is relatively difficult to solve in closed form in general, as the optimal \( g \) will unfortunately depend on both \( n \) and \( Q \), but only through the matrix \( C = \Oc(n^{-1}) \). Two cases are immediate. Firstly, if \( A Q^{-1} = c I \) for some \( c >0 \), e.g. when \( K=2 \), then \( (g I + C)^{-2} = (g + v c/n)^{-2} I  \) cancels from both sides of \refEq{eqGaussOptimalFactorisation2} and \( g = \tfrac{2}{K} \delta ' A \delta \) for every \( n \). Secondly, the dependence on \( n \) and \( Q \) vanishes for \( n \) large, as the Neumann series
\begin{align}
(g I + C)^{-2} = \tfrac{1}{g^{2}} \sum_{j=0}^{\infty} (j+1) ( - \tfrac{1}{g} C)^{j} = \tfrac{1}{g^{2}} \Big ( I - \tfrac{2}{g} C + \Oc(n^{-2}) \Big ), 
\end{align}
implies that, uniformly for \( g \) in any compact subset of \( (0, \infty) \): %
\begin{align}
2 M = \tfrac{1}{g^{2}} \tr [ v A \delta \delta' - g I ] - \tfrac{2}{g^{3}} \Big ( v \delta ' C A \delta - g \tr [C] \Big ) + \Oc(n^{-2}) , 
\end{align}
by linearity of the trace operator, where the second term is \( \Oc(n^{-1}) \). 

For large \( n \) the optimal \( g \) solves \( \tr [ v A \delta \delta' - g I] = 0 \), hence, \( g_{0} := \tfrac{ \tr [ v A \delta \delta' ] }{K-1} = \tfrac{2}{K} \delta ' A \delta \). This zero is a maximiser, since the leading term \( \tfrac{1}{g^{2}} ( v \delta' A \delta - g (K-1)) \) is positive for smaller \( g \) and negative for larger \( g \). That is, 
\begin{align}
g = \tfrac{2}{K} \Big ( \sum_{k=2}^{K} \delta_{k}^{2} - \tfrac{2}{K-1} \sum_{k =2}^{K} \sum_{l > k}^{K} \delta_{k} \delta_{l} \Big) .
\end{align}
This solution is appealing as it is independent of \( n \) and the ratios \( q_{k} \).

For the higher order terms we note that \( g = g_{0} + g_{1} n^{-1} + \Oc(n^{-2}) \). Collecting the terms of order \( n^{-1} \) gives \( (K-1) g_{1} = 2 \tr[C] - \tfrac{ 2}{g_{0}} v \delta ' C A \delta \). Hence, the optimal \( g \) satisfies
\begin{align}
g = \tfrac{2}{K} \delta ' A \delta + \tfrac{4}{K n } \Big ( \tr [ A Q^{-1} ] - (K-1) \tfrac{ \delta ' A Q^{-1} A \delta}{ \delta ' A \delta} \Big ) + \Oc ( n^{-2}) . 
\end{align}
The correction term depends on \( Q \) and on the direction of \( \delta \), can have either sign, and vanishes when \( A Q^{-1} \) is proportional to the identity. More generally, with \( a_{j} := v \delta ' C^{j} A \delta \) and \( t_{j} := \tr [ C^{j} ]  \), which are both \( \Oc ( n ^{-j}) \), the exact first order condition reads 
\begin{align}
\sum_{j=0}^{\infty} (j+1) (-1)^{j} g^{-j} a_{j} = g \sum_{j=0}^{\infty} ( j+1) (-1)^{j} g^{-j} t_{j}, 
\end{align}
and the term \( g_{j} = \Oc(n^{-j}) \) in the expansion \( g = \sum_{j=0}^{\infty} g_{j} \)  follows recursively by collecting the terms of order \( n^{-j} \). \( \hfill \qed \)

\subsection{Proof of \refThm{thmGrowExtensionZ}}
\label{appGrowExtensionZ}
By considering the least favourable distribution we create a saddle point. Let \( \eta(\vec{\delta}, \theta) \) be the expected logarithmic growth rate under \( \vec{\delta} \) of the \( E \)-variable with tuning parameter \( \theta \). If \( \theta^{*} \in \Theta \) is optimal for a data governing \( \vec{\delta}^{*} \in \Delta \), then 
\begin{align}
\label{eqOptimalTheta}
\eta(\vec{\delta}^{*}, \theta) \leq \eta(\vec{\delta}^{*}, \theta^{*}) \text{ for all } \theta \in \Theta \Leftrightarrow \sup_{\theta \in \Theta} \eta(\vec{\delta}^{*}, \theta) = \eta(\vec{\delta}^{*}, \theta^{*}) . 
\end{align}
If data governing \( \vec{\delta}^{*}  \) is least favourable for tuning \( \theta^{*} \in \Theta \), then
\begin{align}
\label{eqDeltaLeastFavourable}
\eta(\vec{\delta}, \theta^{*}) \geq \eta(\vec{\delta}^{*}, \theta^{*}) \text{ for all } \vec{\delta} \in \Delta \Leftrightarrow \inf_{\vec{\delta} \in \Delta} \eta( \vec{\delta}, \theta^{*}) = \eta(\vec{\delta}^{*}, \theta^{*}) . 
\end{align}
For any fixed \( \theta \in \Theta \), \( \vec{\delta} \in \Delta \) and by definition of \( \inf \) and \( \sup \)
\begin{align}
\inf_{\vec{\delta} ' \in \Delta} \eta(\vec{\delta}', \theta) \leq \eta( \vec{\delta}, \theta) \leq \sup_{\theta' \in \Theta} \eta ( \vec{\delta}, \theta ') .
\end{align}
Taking \( \sup_{\theta \in \Theta} \) on the left and \( \inf_{\vec{\delta} \in \Delta} \) on the right we get 
\begin{align}
\sup_{\theta \in \Theta} \inf_{\vec{\delta} \in \Delta} \eta ( \vec{\delta}, \theta) \leq	 \inf_{\vec{\delta} \in \Delta} \sup_{\theta \in \Theta} \eta(\vec{\delta}, \theta)  . 
\end{align}
By definition of \( \theta^{*} \) and \( \vec{\delta}^{*} \) we have 
\begin{align}
\eta(\vec{\delta}^{*}, \theta^{*}) \overset{\refEq{eqDeltaLeastFavourable}}{=} & \inf_{\vec{\delta} \in \Delta} \eta(\vec{\delta}, \theta^{*}) \leq  \sup_{\theta \in \Theta} \inf_{\vec{\delta} \in \Delta} \eta(\vec{\delta}, \theta) \\
\leq & \inf_{\vec{\delta} \in \Delta} \sup_{\theta \in \Theta} \eta(\vec{\delta}, \theta) \leq \sup_{\theta \in \Theta} \eta(\vec{\delta}^{*}, \theta) \overset{\refEq{eqOptimalTheta}}{=} \eta (\vec{\delta}^{*}, \theta^{*}) . 
\end{align}
Hence, 
\begin{align}
\eta( \vec{\delta}^{*}, \theta^{*}) = \inf_{\vec{\delta} \in \Delta} \eta( \vec{\delta}, \theta^{*}) = \max_{\theta \in \Theta} \inf_{\vec{\delta} \in \Delta} \eta( \vec{\delta}, \theta) = \min_{\vec{\delta} \in \Delta} \sup_{\theta \in \Theta} \eta(\vec{\delta}, \theta) . 
\end{align}
Concretely, since \( \Ef_{\vec{\delta}} [ \vec{R} ] = \sigma \vec{\delta}  \), \( \Ef_{\vec{\delta}} [ S_{n} ] = n \vec{\delta}' Q \vec{\delta}_{s} \), \( \eta(\vec{\delta}, \vec{\delta}_{s}) := \Ef_{\vec{\delta}} [ \log E^{\vec{\delta}_{s}, A}_{n} ]  \): 
\begin{align}
\eta(\vec{\delta}, \vec{\delta}_{s}) =  n \vec{\delta}' Q \vec{\delta}_{s} - \tfrac{n}{2} \vec{\delta}_{s} ' Q \vec{\delta}_{s} = \tfrac{n}{2} \vec{\delta}' Q \vec{\delta} - \tfrac{n}{2} (\vec{\delta}- \vec{\delta}_{s}) ' Q (\vec{\delta} - \vec{\delta}_{s}) . 
\end{align}
For \( \vec{\delta}_{s} \), the half space of \( \vec{\delta} \) solve the following %
\begin{align}
\eta(\vec{\delta}, \vec{\delta}_{s}) - \eta(\vec{\delta}_{s}, \vec{\delta}_{s}) = n ( \vec{\delta} - \vec{\delta}_{s})' Q \vec{\delta}_{s} \geq 0 . 
\end{align}
Thus, \( \vec{\delta}_{s} \) is least favourable for \( \vec{\delta} \) such that \( \vec{\delta} ' Q \vec{\delta}_{s} \geq \vec{\delta}_{s} ' Q \vec{\delta}_{s} \). A direct verification shows that \( \vec{\delta} \not \in \Hc(\vec{\delta}_{s}) \) implies \( \eta( \vec{\delta}, \vec{\delta}_{s} ) < \eta( \vec{\delta}_{s}, \vec{\delta}_{s} ) \), thus, \( \Hc(\vec{\delta}_{s}) \) is maximal. 

For growth rate optimality amongst all \( E \)-variables, let \( E \in \Ec_{n}(\Pc_{A}) \), thus, \( E \geq 0 \) and \( \Ef_{P} [E] \leq 1 \) for every \( P \in \Pc_{A} \). Let \( \Qf_{s} \) be the alternative with \( \vec{\delta}_{s} \) and group means \( \mu_{1}, \ldots, \mu_{K} \), and let \( P_{\mu_{q}} \in \Pc_{A} \) be the null distribution with common mean \( \mu_{q}=\sum_{k=1}^{K} q_{k} \mu_{k} \). Then \( U_{1} \) in \refEq{eqKSampleLikelihood} is the same under \( \Qf_{s} \) and \( P_{\mu_{q}} \), so the likelihood ratio of the full data \( Y^{n} \) of \( \Qf_{s} \) over \( P_{\mu_{q}} \) equals \( E^{\vec{\delta}_{s}, A}_{n} \). By Jensen's inequality and the change of measure: 
\begin{align}
\Ef_{\vec{\delta}_{s}} [ \log E ] - \Ef_{\vec{\delta}_{s}} [ \log E^{\vec{\delta}_{s}, A}_{n} ] = & \Ef_{\vec{\delta}_{s}} [ \log E/ E^{\vec{\delta}_{s}, A}_{n}] \\
\leq & \log \Ef_{\vec{\delta}_{s}} [ E/ E^{\vec{\delta}_{s}, A}_{n}] = \log \Ef_{ \mu_{q} } [ E ] \leq 0 
\end{align}
Hence, \( \inf_{\vec{\delta} \in \Delta} \Ef_{\vec{\delta}} [ \log E] \leq \Ef_{\vec{\delta}_{s}} [ \log E ] \leq \eta(\vec{\delta}_{s}, \vec{\delta}_{s}) = \tfrac{n}{2} \vec{\delta}_{s} '  Q \vec{\delta}_{s} \). 

\textbf{Gaussian mixtures:} 
We redefine \( \eta(\delta, g) := \Ef_{\vec{\delta}} [ \log E^{g, A}]  \), which by the cyclic property of the trace in \refEq{eqMaximinCriterion} can be written as 
\begin{align}
\eta(\vec{\delta}, g) := c(g) + \tfrac{1}{2} \vec{\delta} ' V_{g} \vec{\delta} , 
\end{align}
where \( c(g) := - \tfrac{1}{2} \log \Big ( \tfrac{K}{2^{K-1}} \det ( g n Q + vA) \Big ) + \tfrac{ g n}{2} \tr \big ( ( g n Q + v A)^{-1} Q \big ) \) and \( V_{g} := g n^{2} Q (g n Q + v A)^{-1} Q \). The matrix \(  V_{g}  \) is positive definite, which makes \( \eta(t \vec{\delta}, g) \) strictly increasing in \( | t | \) for every \( \vec{\delta} \neq 0 \). Those \( \vec{\delta} \) for which \( g \) is grow solves
\begin{align}
\eta( \vec{\delta}, g) - \eta( \vec{\delta}_{s}, g) = \tfrac{1}{2} ( \vec{\delta}' V_{g} \vec{\delta} - \vec{\delta}_{s}' V_{g} \vec{\delta}_{s}) \geq 0 . 
\end{align}
A direct verification shows that with \( g_{s} \) optimised for some \( \delta_{s} \) that \( \vec{\delta} \not \in \Delta(g_{s}) \) implies \( \eta( \vec{\delta}, g_{s}) < \eta( \vec{\delta}_{s}, g_{s}) \), thus, \( \Delta(g_{s}) \) is maximal. \( \hfill \qed \)

\subsection{Proof of \refLem{lemPowerlessDataFiltrationNormal}}
\label{appPowerlessDataFiltrationNormal}
Without loss of generality we assume \( \sigma = 1 \). Let \( M \) be a test (super)martingale relative to the data filtration \( \Fc \) with \( M_{n} := m_{n}(Y^{n}) \), then by independence we have for any \( \bar{\mu} \in \R \) 
\begin{align}
\label{eqMGaleFn}
\int m_{n}(y, Y^{n-1}) p( y - \bar{\mu}) \der y \leq m_{n-1}(Y^{n-1}), \quad P_{\bar{\mu}}- \text{almost surely},
\end{align}
where \( p \) is the standard normal density. Denote \( N_{\bar{\mu}} \) for the \( P_{\bar{\mu}} \) null set and recall that \( p > 0 \) Lebesgue almost everywhere, and we define \( N := \cup_{\bar{\mu} \in \Q} N_{\bar{\mu}} \). The laws of \( Y^{n-1} \) under \( P_{\bar{\mu}} \), \( \bar{\mu} \in \R \), and under \( \Qf \) are mutually absolutely continuous, so \( N \) is a null set under each of them. 

Hence, \refEq{eqMGaleFn} holds for any rational \( \bar{\mu} \), and if \( \bar{\mu} \in \R \setminus \Q \) we have \( \bar{\mu}_{m} \rightarrow \bar{\mu} \) for rational \( \bar{\mu}_{m} \) for which we apply Fatou's lemma yielding 
\begin{align}
\nonumber
\int m_{n}(y, Y^{n-1}) p( y - \bar{\mu}) \der y \leq \liminf \int m_{n}(y, Y^{n-1}) p( y - \bar{\mu}_{m} ) \der y \leq m_{n-1}(Y^{n-1})
\end{align}
for all \( Y^{n-1} \in N^{c} \). Hence, \refEq{eqMGaleFn} holds simultaneously for all \( \bar{\mu} \in \R \). Let \( \Qf \) be an alternative, thus, \( q > 0 \) Lebesgue almost everywhere with \( \mu_{k} \neq \mu_{l} \) for some \( k, l \in [K] \), then \refEq{eqMGaleFn} also holds \( \Qf \)-almost surely with \( \bar{\mu} \) replaced by \( \mu_{k_{n}} \), where the group \( k_{n} \) is \( \Fc_{n-1} \)-measurable. \( \hfill \qed \)

\subsection{Proof of \refThm{thmForcedNormalErrorsPa}}
\label{appForcedNormalErrorsPa}
Under the null the unscaled prediction error is \( \tilde{W}_{n+1} = Y_{n+1} - \bar{Y}_{n} = \epsilon_{n+1} - \bar{\epsilon}_{n} \), hence, \( \Ef [ \tilde{W}_{n+1} ] = 0 \) by assumption. By conditional Jensen's inequality and by assumption \refEq{eqForcedNormal}: 
\begin{align}
\nonumber
\exp ( \lambda \Ef [ \tilde{W}_{n+1} \, | \, \Fc_{A, n}] ) \leq \Ef [ e^{\lambda \tilde{W}_{n+1}} \, | \, \Fc_{A, n}] \leq e^{\lambda^{2} \omega^{2}/2} \Rightarrow \lambda \Ef [ \tilde{W}_{n+1} \, | \, \Fc_{A, n}] \leq \lambda^{2} \omega^{2} /2 . 
\end{align}
Let \( \lambda_{j} \rightarrow 0 \) as \( j \rightarrow \infty \), each with a null set \( N_{j} \), and \( N := \cup_{j} N_{j} \). Dividing by \( \lambda_{j} \) yields outside \( N \) that \( \Ef [ \tilde{W}_{n+1} \, | \, \Fc_{A, n}] \leq \lambda_{j} \omega^{2} / 2 \rightarrow 0 \) when \( \lambda_{j} > 0 \), or \( \Ef [ \tilde{W}_{n+1} \, | \, \Fc_{A, n}] \geq \lambda_{j} \omega^{2}/2 \rightarrow 0 \) when \( \lambda_{j} < 0 \). By \( \Ef [ \tilde{W}_{n+1} ] = 0 \) we conclude equality in either case. 

Under the null \( \Fc_{A, n} = \sigma( \epsilon_{2} - \epsilon_{1}, \ldots, \epsilon_{n} - \epsilon_{1}) \), which is independent of \( \epsilon_{n+1} \). Let \( L := \sum_{t=1}^{n} \epsilon_{t} \) and \( M_{j-1} := \epsilon_{j} - \epsilon_{1} \) for \( j \in [2:n] \), thus, \( p := n-1 \geq 2 \) by the assumption \( n \geq 3 \), then
\begin{align}
\label{eqUseKlr521} 
0 = \Ef[ \tilde{W}_{n+1} \, | \, \Fc_{A, n} ] = \Ef [ \epsilon_{n+1} ] - \Ef [ \bar{\epsilon}_{n} \, | \, \epsilon_{2} - \epsilon_{1}, \ldots, \epsilon_{n} - \epsilon_{1} ] = - \frac{1}{n} \Ef [ L \, | \, M^{p}] . 
\end{align}
Theorem~{5.2.1} of \citet{kagan1973characterization} applies: the \( M_{j} \) are in canonical form with \( \epsilon_{1} \) as the one remaining variable, and the matrix of its coefficients is the single column \( (-1, \ldots, -1)' \in \R^{p} \). There is no other column that it can be proportional to, and because it has \( p \geq 2 \) nonzero entries it is not proportional to a column of \( I_{p} \). Hence, \( \epsilon_{1}, \ldots, \epsilon_{n} \) are normally distributed and by assumption independent, thus, \( \cov(\epsilon_{t}, \epsilon_{s}) = 0 \) for \( s \neq t \in [n] \). We show that they have the same variance by studying the covariance between \( L \) and \( M_{j-1} \) for a \( j \in [2:n] \). By assumption \( \Ef [ L ] = \Ef[M_{j-1} ] = 0 \) and by the tower property 
\begin{align}
\cov(L, M_{j-1}) = \Ef[ L M_{j-1}] = \Ef[ \Ef[ L M_{j-1} \, | \, M^{p}] ] = \Ef[ M_{j-1} \Ef[ L \, | \, M^{p}] ] = 0 ,
\end{align}
where the last equality follows from \refEq{eqUseKlr521}. Hence, 
\begin{align}
0 = \cov(L, M_{j-1}) = \sum_{t=1}^{n} \cov(\epsilon_{t}, \epsilon_{j}) - \sum_{t=1}^{n} \cov(\epsilon_{t}, \epsilon_{1}) = \var(\epsilon_{j}) - \var(\epsilon_{1}).
\end{align}
Thus, \( \epsilon_{t} \iidSim \Nc(0, \kappa^{2}) \) for \( t \in [n] \), hence, \( \bar{\epsilon}_{n} \sim \Nc(0, \kappa^{2}/n) \), which is independent of \( \epsilon_{n+1} \). Taking expectations in \refEq{eqForcedNormal} and the normal moment generating function (mgf) then yield 
\begin{align}
\nonumber
\Ef [  e^{\lambda \epsilon_{n+1}} ] \exp \big ( \tfrac{\lambda^{2} \kappa^{2}}{2 n} \big ) = \Ef [ e^{\lambda \tilde{W}_{n+1}} ] \leq \exp \big ( \tfrac{\lambda^{2}}{2} \omega^{2} \big ) , \text{ thus, } \Ef [  e^{\lambda \epsilon_{n+1}} ] \leq \exp \big ( \tfrac{\lambda^{2}}{2} ( \omega^{2} - \tfrac{\kappa^{2}}{n}) \big ).
\end{align}
If \refEq{eqForcedNormal} holds for all \( n \geq 3 \) with \( \omega^{2} = \sigma^{2} (n+1)/n \), then also \( \epsilon_{n+1} \sim \Nc(0, \kappa^{2}) \), hence, \( \kappa^{2} \leq \sigma^{2} \tfrac{n+1}{n} - \tfrac{\kappa^{2}}{n} \), that is, \( \kappa^{2} \leq \sigma^{2} \). \( \hfill \qed \)

 \section{Proofs for \( \Pc_{B} \): Normal errors with unknown \( \sigma \)}
\subsection{Proof of \refThm{thmSaviAnova}: \( E^{\delta, B}_{n} \) as a product}
\label{appThmSaviAnova}
The statistic \( E^{\vec{\delta}, B}_{n} \) is a (marginal) likelihood ratio, which integrates out \( \sigma \propto \sigma^{-1} \) in both the numerator (associated to \( \vec{\delta} \)) and the denominator. The integral in the numerator gives rise to the hypergeometric functions (e.g. the appendix of \citealp{gronau2020informed}), and the denominator is a gamma function. %
\begin{figure}[ht]
\centering
\begin{tikzpicture}[scale=1,>=stealth]
\node at (2.6,3.75) {\footnotesize Space of the (normalised) prediction errors};
\draw[->] (-0.3,0)--(5.4,0);
\node[above] at (5.0,0.02) {\footnotesize old errors};
\draw[->] (0,-1.9)--(0,3.1) node[above]{\footnotesize new error};
\draw[gray] (0,-1.5) arc (-90:90:1.5);
\node[gray,right] at (1.1,-1.2) {\footnotesize unit circle};
\draw[very thick,->] (0,0)--(4.2,0);
\draw[very thick,->] (0,0)--(4.2,2.5);
\draw[dashed] (4.2,0)--(4.2,2.5);
\draw (4.0,0)--(4.0,0.2)--(4.2,0.2);
\node[below] at (3.25,-0.02) {\footnotesize \( \|w^{n}\|=\sqrt{\cText{sst}_{n}} \)};
\node[right] at (4.2,1.2) {\footnotesize \( w_{n+1} \)};
\node[above,rotate=30.8] at (2.75,1.68) {\footnotesize \( \|w^{n+1}\|=\sqrt{\cText{sst}_{n+1}} \)};
\node[above right=-2pt] at (4.2,2.5) {\footnotesize \( w^{n+1} \)};
\draw (0.8,0) arc (0:30.8:0.8); \node at (1.02,0.27) {\footnotesize \( \theta \)};
\fill (1.5,0) circle (1.6pt); \fill (1.288,0.768) circle (1.6pt);
\node[below] at (1.3,-0.02) {\footnotesize \( (u^n,0) \)};
\node[above left=-1pt] at (1.288,0.768) {\footnotesize \( u^{n+1} \)};
\end{tikzpicture}
\caption{The data can be viewed being realised on a unit sphere and a new observation can be parametrised by the angle \( \theta \) it makes relative to the old directions denoted by \( (u^{n}, 0) \), where \( u^{n} := w^{n} / \| w^{n} \| \). The new vector \( w^{n+1} \) is the old one, of length \( \|w^n\| \), plus a step \( w_{n+1} \) along the new axis; \( \theta \) is the angle between old and new directions, and \( u^{n+1} \) is where \( w^{n+1} \) meets the unit circle. 
\label{figAngle}}
\end{figure}
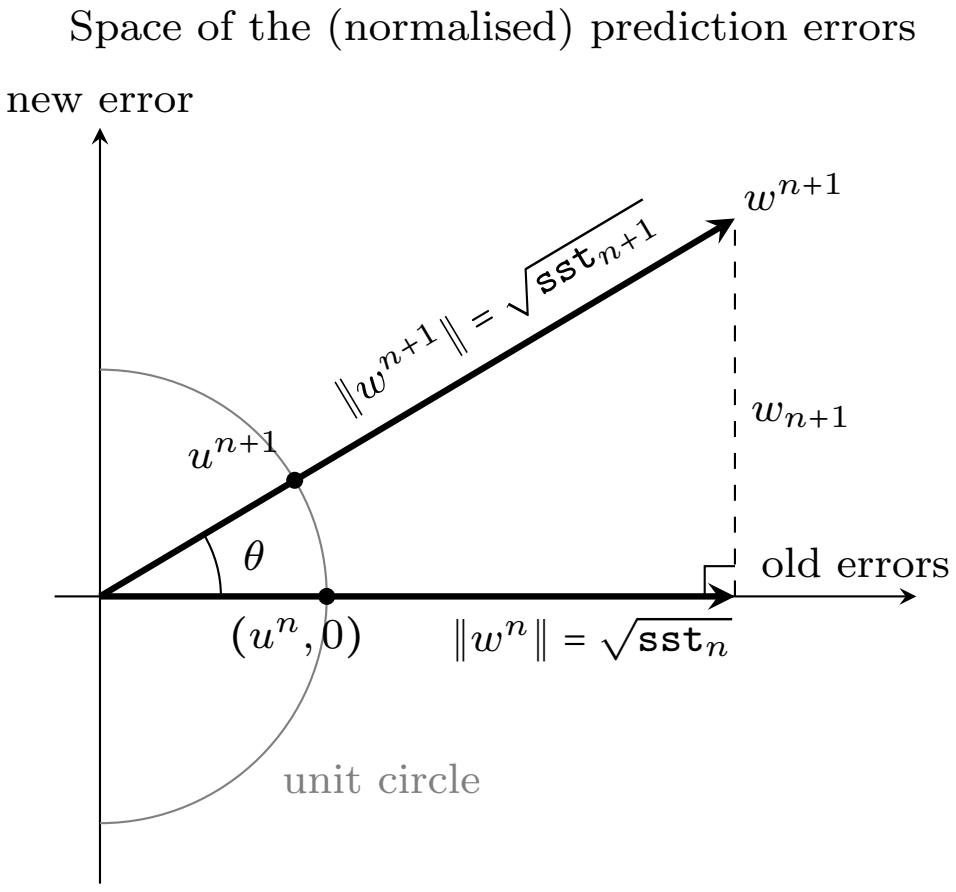
To show that it is a martingale in the corresponding filtration, we write the likelihood ratio in (conditional) product form, for which we use polar coordinates, see \refFig{figAngle}. Recall that \( W^{n} := (W_{2}, \ldots, W_{n}) \) consists of \( m:= n-1 \) terms, which we, by abuse of notation,  refer to as \( W^{m} := (W_{1}, \ldots, W_{m}) \) instead. We first express \( W^{m} \) in terms of the direction vector \( U^{m} := W^{m} / \| W^{m} \| \in \Sf^{m-1} := \{ u \in \R^{m}  \, : \, \| u \| = 1 \} \) and its length \( \rho_{m} := \| W^{m} \| = \sqrt{ \cText{sst}_{m} } \). Because \( Y_{t} \) is assumed to have a density, \( W_{1} :=  \tfrac{1}{\sqrt{2}} (Y_{2} - \bar{Y}_{1}) \neq 0 \) and \( U_{1} \in \{ -1, +1 \} \) almost surely. 

The change of variables \( w^{m} := \rho_{m} \sigma u^{m} \) applied to \refEq{eqKSampleLikelihoodMarginal} yields: 
\begin{align}
\nonumber
\int_{\R^{m}} p(w^{m}  \, | \, \vec{\varphi}, \sigma ) \der w^{m} = \int_{\Sf^{m-1}} \int_{0}^{\infty} p( \rho_{m} \sigma u^{m}  \, | \, \vec{\varphi}, \sigma ) \rho_{m}^{m-1}  \sigma^{m}  \der \rho_{m} \Sf^{m-1}(\der u^{m}) .
\end{align}
We have \( p( \rho_{m} \sigma u^{m}  \, | \, \vec{\varphi}, \sigma ) = p( \rho_{m}  \, | \, \vec{\varphi}, \sigma,  u^{m} )p(u^{m} \, | \, \vec{\varphi}, \sigma) \), where %
%
%
%
\begin{align}
p(u^{m}   \, | \, \vec{\varphi}, \sigma) = &\int_{0}^{\infty} p( \rho_{m} \sigma u^{m}  \, | \, \vec{\varphi}, \sigma ) \rho_{m}^{m-1}  \sigma^{m}  \der \rho_{m}  \\
= & (2 \pi )^{-\tfrac{m}{2}} \int_{0}^{\infty} \rho_{m}^{m-1} \exp \Big ( - \tfrac{1}{2 } \| \rho_{m} u^{m} - X_{m} \vec{\delta} \|^{2}  \Big ) \der \rho_{m} \\
= & (2 \pi )^{-\tfrac{m}{2}} e^{- \tfrac{V_{m}}{2} } \int_{0}^{\infty} \rho_{m}^{m-1} \exp \Big ( - \tfrac{1}{2 } \rho_{m}^{2} + \rho_{m} \la u^{m}, X_{m} \vec{\delta} \ra   \Big ) \der \rho_{m} \\
= & (2 \pi )^{-\tfrac{m}{2}} e^{- \tfrac{V_{m}}{2} } c_{m} \Phi_{m}( a_{m} ) , \text{ where } c_{m} := 2^{\tfrac{m}{2}-1} \Gamma( \tfrac{m}{2}), %
\end{align}
and where \( a_{m} :=  \la u^{m}, X_{m} \vec{\delta} \ra  \), \( V_{m}  \) as in \refEq{eqKExponentialMartingale}, and \( \Phi_{m}(a) := \Ef_{\chi_{m}} [ e^{a \rho_{m}}]  \) denotes the mgf of a \( \chi_{m} \)-distribution. The analytical form of \( \Phi_{m} \) is the aforementioned hypergeometric functions. Importantly, \( p(u^{m}   \, | \, \vec{\varphi}, \sigma) \) does not depend on \( \bar{\mu} \) and \( \sigma > 0 \), \( \sigma(U^{m}) = \Fc_{B,m} \) as \( U^{m} = ( \tfrac{W^{m}}{|W_{1}|}  ) / (  \| \tfrac{W^{m}}{|W_{1} |} \|)  \), and 
\begin{align}
E^{\vec{\delta}, B}_{m} = \frac{ p(u^{m}  \, | \, \vec{\delta}) }{ p(u^{m} ) } = e^{- \tfrac{V_{m}}{2} } \Phi_{m}( a_{m} ) . 
\end{align}
For the product form of \( E^{\vec{\delta}, B}_{m+1} \) we note that a new observation extends the vector of prediction errors to \( W^{m+1} = (W^{m}, W_{m+1}) \), which then has squared length \( \| W^{m} \|^{2} + W_{m+1}^{2} \). Geometric intuition (\refFig{figAngle}) helps us isolate the contribution of \( W_{m+1} \) given the past by defining \( \theta := \tan^{-1} ( W^{m+1}/ \| W^{m} \| ) \) such that %
%
%
\begin{align}
u^{m+1} = ( u^{m} \cos(\theta), \sin(\theta))  \text{ where } \cos (\theta) = \tfrac{ \| w^{m} \|}{ \| w^{m+1} \|}, \, \sin(\theta) = \tfrac{w_{m+1}}{\| w^{m+1} \|} .
\end{align}
Similarly, we have \( V_{m+1} = V_{m} + (\vec{x}_{m+1}' \vec{\delta})^{2} \) and 
\begin{align}
\label{eqAngleCoefficients}
a_{m+1} = \la %
\begin{pmatrix}
u^{m} \cos(\theta) \\
\sin(\theta)
\end{pmatrix}
, %
\begin{pmatrix}
X_{m}  \vec{\delta} \\
\vec{x}_{m+1}' \vec{\delta}
\end{pmatrix}
\ra %
= a_{m} \cos(\theta) + b_{m+1} \sin ( \theta),  
\end{align}
where \( b_{m+1} := \vec{x}_{m+1}' \vec{\delta} \). Hence, \( E^{\vec{\delta}, B}_{m+1} = E^{\vec{\delta}, B}_{m} O^{\vec{\delta}, B}_{m+1} \), where 
\begin{align}
O^{\vec{\delta}, B}_{m+1} = \frac{p(\theta  \, | \, u^{m}, \vec{\delta})}{p(\theta  \, | \, u^{m})} = e^{-\tfrac{ b_{m+1}^{2}}{2}} \frac{ \Phi_{m+1}( a_{m} \cos(\theta) + b_{m+1} \sin(\theta) )}{\Phi_{m}(a_{m})}  . 
\end{align}
Clearly, \( O^{\vec{\delta}, B}_{m+1} = O^{\vec{\delta}, B}_{m+1}(\theta) \) and the goal is to show that \( \Ef_{P} [ O^{\vec{\delta}, B}_{m+1}(\theta) \, | \, \Fc_{B,m}] = 1 \), where the expectation is over the new angle \( \theta = \theta_{m+1} \). Note that with \(  g(\theta) := a_{m} \cos(\theta) + b_{m+1} \sin(\theta) \) and by definition of \( \Phi_{m+1} \), we have 
\begin{align}
\label{eqTargetMgfNormal}
\Ef_{P} [ \Phi_{m+1} ( g(\theta) )  \, | \, \Fc_{B,m}] = & \int \int e^{ \rho_{m+1} a_{m} \cos ( \theta) + b_{m+1} \sin(\theta) } \der P( \rho_{m+1}, \theta \, | \,  u^{m}) .  
\end{align}
The martingale property is proved once \refEq{eqTargetMgfNormal} is shown to equal \( \Phi_{m}(a_{m}) e^{b _{m+1}^{2}}  \), where we recall that \( a_{m}, b_{m+1} \in \sigma(U^{m}) = \Fc_{B,m} \). The integral simplifies if \( \rho_{m+1} \perp \theta \perp U^{m} \), as \( a_{m} \) and \( b_{m+1} \) can then be viewed as constant. 

The required independence follows from \refLem{lemHelmertMatrix}, which shows that \( \tfrac{W^{m+1}}{\sigma}  \sim \Nc(0, I_{m+1}) \) under every \( P \in \Pc_{B} \). Hence, the new prediction error is independent of the old ones: \( W_{m+1} \perp W^{m} \isDist (\rho_{m}, U^{m}) \). \refLem{lemLengthDirection}(a) shows that for all \( P \in \Pc_{B} \): \( \rho_{m} \perp U^{m} \). \refLem{lemHelmertMatrix} further shows that \( \theta \isDist \tan^{-1} ( Z/ \rho_{m})\), where \( Z := W_{m+1} / \sigma \sim \Nc(0, 1) \), \( \rho_{m} := \| W^{m} \| / \sigma \sim \chi_{m} \), thus, \( Z \perp \rho_{m} \perp U^{m} \). \refLem{lemPolarCoordinates} shows that the new angle is independent of the new length: \( \theta \perp \rho_{m+1} \), where \( \rho_{m+1} := \| W^{m+1} \|/\sigma \sim \chi_{m+1}  \) and \( \theta \) has a density \( p(\theta) \propto \cos^{m-1}(\theta) \) on \( (- \pi/2, \pi/2) \). Importantly, \( \rho_{m} = \rho_{m+1} \cos(\theta)  \) and \( Z  = \rho_{m+1} \sin (\theta) \), \refFig{figAngle}, hence, both \( \theta \) and \( \rho_{m+1} \) are functions of \( (\rho_{m}, Z) \) and therefore also independent of \( U^{m} \), thus, \( a_{m} \) can indeed be treated as fixed. By definition of the mgf \( \Phi_{m+1}(g(\theta)) \): 
\begin{align}
\label{eqMgfDirectionsNormal}
\Ef_{P} [ \Phi_{m+1}(g(\theta))  \, | \, \Fc_{B, m}]  & = \int \int e^{\rho_{m+1} g(\theta) } p( \rho_{m+1}) p(\theta) \der \rho_{m+1} \der \theta \\
\nonumber
& = \Ef_{P} [ \exp( a_{m} \rho_{m+1} \cos(\theta) + b_{m+1} \rho_{m+1} \sin(\theta) )  \, | \, \Fc_{B, m} ] \\
\label{eqMgfDirectionsNormal0}
& =  \Ef_{\chi_{m}} [ e^{a_{m} \rho_{m}}] \Ef_{Z} [e^{b_{m+1} Z}] = \Phi_{m}(a_{m}) \exp( \tfrac{b_{m+1}^{2}}{2})
\end{align}
where \( p( \rho_{m+1})  \) is a \( \chi_{m+1} \) density, \( p(\theta) \) the density of \( \theta \), and the last line is due to \( \rho_{m} \perp Z \) and \( (\rho_{m}, Z) \perp U^{m} \). Hence, \( \Ef_{P} [ O^{\vec{\delta}, B}_{m+1}  \, | \, \Fc_{B,m}] = 1 \). \( \hfill \qed \)

\begin{lemma}[Polar coordinates]
\label{lemPolarCoordinates}
Let \( (\rho_{m}, Z) \in ( \R_{+}, \R) \) and define 
\begin{align}
\rho_{m+1} := \sqrt{ \rho_{m}^{2} + Z^{2}} , \text{ and } \tan( \theta ) := Z/ \rho_{m} .
\end{align}
If \( \rho_{m} \perp Z \) with \( \rho_{m} \sim \chi_{m} \) and \( Z \sim \Nc(0,1) \), then \( \rho_{m+1} \sim \chi_{m+1} \) with \( \rho_{m+1} \perp \theta \) and \( \theta \) has density \( p(\theta) = \Gamma( \tfrac{m+1}{2}) / ( \sqrt{\pi} \Gamma( \tfrac{m}{2})) \cos^{m-1} ( \theta) \) on \( ( - \pi/2, \pi/2) \).  \( \hfill \diamond \)
\end{lemma}

\begin{proof}
Note that \( \rho_{m} = \rho_{m+1} \cos(\theta), z= \rho_{m+1} \sin (\theta) \), thus, \( \der \rho_{m} \der z = \rho_{m+1} \der \rho_{m+1} \der \theta \). With \( c :=  (2 \pi)^{-1/2} / c_{m} \), where \( c_{m} = 2^{\tfrac{m}{2}-1} \Gamma( \tfrac{m}{2}) \) normalises the \( \chi_{m} \) density: 
\begin{align}
p(\rho_{m}, z) \der \rho_{m} \der z & =  c \rho_{m}^{m-1} e^{- \tfrac{ \rho_{m}^{2} + z^{2} }{2}} \der \rho_{m} \der z = c \rho_{m+1}^{m-1} \cos^{m-1}(\theta) e^{- \tfrac{\rho_{m+1}^{2}}{2}} \rho_{m+1} \der \rho_{m+1} \der \theta \\ 
& = \Big [ \tfrac{1}{c_{m+1}} \rho_{m+1}^{m} e^{- \tfrac{\rho_{m+1}^{2}}{2}} \der  \rho_{m+1} \Big ] \Big [ c \, c_{m+1} \cos^{m-1}(\theta) \der \theta \Big ] ,
\end{align}
on \( (0, \infty) \times (-\pi/2, \pi/2) \). The joint density factorises into the \( \chi_{m+1} \) density and \( p(\theta) \), which shows independence, and \( c \, c_{m+1} = \Gamma( \tfrac{m+1}{2}) / ( \sqrt{\pi} \Gamma( \tfrac{m}{2})) \) is the normalisation constant of \( p(\theta) \). 
\end{proof}

\subsubsection{Proof of \refThm{thmSaviAnova}: The Gaussian mixture \( E^{g, B}_{n} \)}
The mixture form \( E^{g, B}_{n} \) follows from normal-normal conjugacy, thus, completing the squares:  
Let \( \vec{\delta} \sim \Nc(0, \Omega^{-1}) \) and \( N := n Q \), then 
the quadratic in the exponential is 
\begin{align}
U(\vec{R}, \vec{\delta}) := & ( \vec{R}- \vec{\delta})' N (\vec{R} - \vec{\delta}) + \vec{\delta}' \Omega \vec{\delta} \\
= & (\vec{\delta} - B \vec{R})' (N + \Omega) (\vec{\delta} - B \vec{R}) + \vec{R}' (N - N (N + \Omega)^{-1} N) \vec{R} , 
\end{align}
where \( B := (N + \Omega)^{-1} N  \). The Gaussian integral yields 
\begin{align}
\nonumber
p(y^{n} \, | \, \sigma) = \big ( \tfrac{ |\Omega|}{ (2 \pi)^{n-1} n | N + \Omega |} \big )^{\tfrac{1}{2}} \sigma^{-(n-1)} \exp \big ( - \tfrac{1}{2 \sigma^{2}} \big [ \cText{ssw} + \vec{R}' [N - N (N + \Omega)^{-1} N] \vec{R} \big ] \big ). 
\end{align}
The numerator of \( E^{g, B}_{n} \) is \( p_{1}(y^{n}) := \int p(y^{n} \, | \, \sigma) \sigma^{-1} \der \sigma \) and given by 
\begin{align}
\nonumber
p_{1}(y^{n}) = & \big ( \tfrac{ |\Omega|}{(2 \pi)^{n- 1} n | N + \Omega |} \big )^{\tfrac{1}{2}}  \int \sigma^{-n} \exp \Big ( - \tfrac{1}{2} \Big [ \cText{ssw} + \vec{R}' N(N+\Omega)^{-1} \Omega \vec{R} \Big ] \sigma^{-2} \Big ) \der  \sigma \\
= & \Big ( \frac{ |\Omega|}{ | N + \Omega |} \Big )^{\tfrac{1}{2}}  \frac{ \Gamma( \tfrac{n-1}{2})}{ 2 \pi^{\tfrac{n-1}{2}} n^{\tfrac{1}{2}} } \Big ( \cText{ssw} + \vec{R}' [N - N (N + \Omega)^{-1} N] \vec{R} \Big )^{-\tfrac{n-1}{2}} .
\end{align}
The ratio of \( p_{1}(y^{n}) \) over \( p_{0}(y^{n}) := \int p(y^{n} \, | \, \vec{\delta} = 0, \sigma) \sigma^{-1} \der \sigma  \) then yields 
\begin{align}
E^{g, B}_{n} := | G_{n} |^{-1/2} \Big ( \tfrac{ \cText{sst}_{n}}{ D_{n}} \Big )^{\tfrac{n-1}{2}}, 
\end{align}
where \( G_{1} := I_{K-1} , \cText{sst}_{1} = D_{1} = 0 \) and for \( n \geq 2 \) 
\begin{align}
G_{n} := I_{K-1} + g n J Q_{n}, \quad D_{n} = \cText{ssw}_{n} + \vec{R}' n Q_{n} G_{n}^{-1} \vec{R}, 
\end{align}
which we use for the product form of \( E^{g,B} \). \( \hfill \qed \)

\subsubsection{Proof of \refThm{thmSaviAnova}: The product form of \( E^{g, B} \)}
The product form of \( E^{g,B} \) can be defined by \( O_{n+1} = E^{g,B}_{n+1} / E^{g,B}_{n} \). Equivalently, the fact that \( E^{g,B}_{n} \) is a Bayes factor implies that \( O_{n+1} \) is a marginal likelihood ratio with the likelihood functions integrated over the posterior. By conjugacy, 
\begin{align}
\vec{\delta}  \, | \, \sigma \sim \Nc( \tfrac{ \hat{\vec{\varphi}}_{n} }{\sigma}, g G_{n}^{-1} J), \text{ where } \hat{\vec{\varphi}}_{n} = ( I_{K-1} - G_{n}^{-1}) \vec{R}_{n} \in \R^{K-1} . 
\end{align}
For the new observation \( Y_{n+1} \) in group \( \vec{e}_{k} := \vec{e}_{k_{n+1}}  \), we have
\begin{align}
(\vec{q}_{n} - \vec{e}_{k_{n+1}} ) ' \vec{\varphi} = \mu_{k} - \sum_{j=1}^{K} q_{j, n} \mu_{j} .
\end{align}
We write \( \xi_{k, n} \) for the sum of grand sample mean and the posterior mean of the deviation of group \( k \), and \( \gamma_{k, n} \) the posterior variance of that deviation: 
\begin{align}
\xi_{k, n} = & \bar{Y}_{n} + \sigma \Ef[ (\vec{q}_{n} - \vec{e}_{k_{n+1}} ) ' \vec{\delta}  \, | \, y^{n}, \sigma] = \bar{Y}_{n} + (\vec{q}_{n} - \vec{e}_{k_{n+1}})' \hat{\vec{\varphi}}_{n} , \\
\gamma_{k, n} = & \var{[(\vec{q}_{n} - \vec{e}_{k_{n+1}}) ' \vec{\delta}  \, | \, y^{n}, \sigma]} = (\vec{q}_{n} - \vec{e}_{k_{n+1}} )' g G_{n}^{-1} J (\vec{q}_{n} - \vec{e}_{k_{n+1}} ) , 
\end{align}
respectively. Hence, 
\begin{align}
\nonumber
\mu_{k}  \, | \, y^{n}, \sigma \sim \Nc \Big ( \xi_{k,n}, \sigma^{2} ( \tfrac{1}{n} + \gamma_{k,n}) \Big ), \quad Y_{n+1}  \, | \, y^{n}, \sigma \sim \Nc \Big ( \xi_{k,n} , \sigma^{2}(1 + \tfrac{1}{n} + \gamma_{k,n}) \Big ),
\end{align}
where the variance of the conditional posterior predictive has \( 1 \) unit of \( \sigma \) for the new error, \( 1/n \) for the uncertainty regarding the weighted grand mean \( \mu_{q} := \sum_{j=1}^{K} q_{j,n} \mu_{j} = \mu_{1} - \vec{q}_{n}' \vec{\varphi} \), which is a posteriori independent of \( \vec{\varphi} \), and \( \gamma_{k,n} \) for the uncertainty about \( \vec{\delta} \) in the direction \( \vec{q}_{n} - \vec{e}_{k} \). The conjugate normal-gamma computations then leads to the product form of \( E^{g, B} \). Alternatively, note that by definition of \( W_{n+1}, X_{n+1} \) %
\begin{align}
\cText{sst}_{n+1} = \cText{sst}_{n} + \tfrac{ ( Y_{n+1} -\bar{y}_{n})^{2}}{1 + \tfrac{1}{n}}, \quad (n+1) Q_{n+1} = n Q_{n} + \tfrac{ (\vec{q}_{n} - \vec{e}_{k_{n+1}} ) (\vec{q}_{n} - \vec{e}_{k_{n+1}} ) \prime }{1 + \tfrac{1}{n}} ,
\end{align}
Thus, \( (n+1) Q_{n+1} \vec{R}_{n+1} = n Q_{n} \vec{r}_{n} + \tfrac{ ( \vec{q}_{n} - \vec{e}_{k_{n+1}} ) ( Y_{n+1} - \bar{y}_{n})}{1+ \tfrac{1}{n}} \) and further rearrangement yields \( O_{n+1}^{B} \). \( \hfill \qed \)

\subsubsection{Proof of \refThm{thmSaviAnova}: Labelling invariance} 
\label{appLabelInvarianceT}
We show that 
\begin{align}
E^{g, B}(Y^{n}) = | I_{K} + \tfrac{ gn}{2} \tilde{Q} |^{-\tfrac{1}{2}} \left ( \frac{  \cText{ssw} + \tilde{Y}' n \tilde{Q}   \tilde{Y} } { \cText{ssw} + \tilde{Y}' [n \tilde{Q} (I_{K} + \tfrac{g n}{2} \tilde{Q})^{-1} ] \tilde{Y }}  \right )^{\tfrac{n-1}{2}} , 
\end{align}
from which we conclude that \( E^{g, B}(Y^{n}) \) is labelling invariant, and in particular, reference group invariant. 

\begin{proof}
Since \( \cText{ssw} \) depends on the sums of squares within each group it remains unaffected by a relabelling. The determinant is addressed in \refApp{appLabelInvarianceZ}. Equality of the numerator follows from \( \vec{R} = C \tilde{Y} \). For the denominator we use Woodbury's identity, which gives 
\begin{align}
n Q ( I + g n J Q)^{-1} = n Q - g n^{2} Q [ gnQ + J^{-1}]^{-1} Q.
\end{align}
Hence, 
\begin{align}
\vec{R} ' [ n Q ( I + gn J Q)^{-1} ] \vec{R} = & \tilde{Y} ' n \tilde{Q} \tilde{Y} - \tfrac{g n^{2}}{2} \tilde{Y} ' \tilde{Q} [ I_{K} + \tfrac{gn}{2} \tilde{Q}]^{-1} \tilde{Q} \tilde{Y} \\
= & \tilde{Y} ' n \tilde{Q} [ I_{K} + \tfrac{gn}{2} \tilde{Q}]^{-1} (I_{K} +  \tfrac{gn}{2} \tilde{Q} - \tfrac{gn}{2} \tilde{Q}) \tilde{Y} 
\end{align} 
and the result follows. 
\end{proof}

\subsubsection{Proof of \refThm{thmSaviAnova}: The approximate optimal Gaussian mixture \( E^{g, B} \)} 
\label{appOptimalGT}
The proof is similar to the one in \refApp{appOptimalGZ}, but due to not being able to compute the expectation \( \Ef_{\Qf} [ \log E_{n}^{g, B} ] \) exactly, we can only find the maximising \( g \) approximately. Let \( \Qf \) be a given alternative with \( \vec{\delta} \neq 0 \). We differentiate the integrand and then take expectations. We define 
\begin{align}
\label{eqHg}
H_{g} := & n Q (I + g n J Q)^{-1} = ( N^{-1} + g J )^{-1} = ( g I + C )^{-1} v A , \\
\tfrac{\partial}{\partial g} H_{g} = & - H_{g} J H_{g} = - ( g I + C)^{-2} v A ,
\end{align}
and note that \( \tfrac{\partial}{\partial g} \log | I + g J N | = \tr [ (g I + C)^{-1} ] \). %
Denote \( M \) for the derivative of \( \Ef_{\Qf} [ \log E_{n}^{g, B} ] \) with respect to \( g \). Taking the logarithm of \( E^{g, B}_{n} \) and differentiating using \refEq{eqHg} yields
\begin{align}
\label{eqExactDerivativeB}
2 M = & - \tr [ (g I + C)^{-1} ] + (n-1) \Ef_{\Qf} \Big [ \frac{ a }{ V + b } \Big ] , \\
\label{eqAB}
\text{where } a := & \tfrac{1}{\sigma^{2}} v \vec{R}' ( g I + C)^{-2} A \vec{R} \text{ and } b := \tfrac{1}{\sigma^{2}} v \vec{R} ' ( g I + C)^{-1} A \vec{R} , 
\end{align}
and where \( V := \cText{ssw}/\sigma^{2} \). The optimal \( g \) is a zero of \( 2 M \), that is, it solves the exact first-order condition \( \tr [ (g I + C)^{-1} ] = (n-1) \Ef_{\Qf} [ a / (V + b) ] \). 

We consider a Taylor expansion. Firstly, \( V \sim \chi^{2}_{n-K} \) is independent of \( \vec{R} \) with mean \( n - K \) and variance \( 2 (n-K) \), and a Taylor expansion of \( V \mapsto 1 / ( V + b) \) around \( n - K \) gives
\begin{align}
\label{eqChiSquareExpansion}
(n-1) \Ef_{\Qf} \Big [ \frac{1}{V + b} \, \Big | \, \vec{R} \Big ] = & (n-1) \Big ( \frac{1}{n - K + b} + \frac{ 2 (n-K) }{ (n - K + b)^{3} } + \Oc(n^{-3}) \Big ) \nonumber \\
= & 1 + \tfrac{1}{n} ( K + 1 - b ) + \Oc(n^{-2}) .
\end{align}
Secondly, as \( \Ef_{\Qf} [ \vec{R} \vec{R}' ] / \sigma^{2} = \delta \delta ' + N^{-1} \), we have
\begin{align}
\label{eqExpectationA}
\Ef_{\Qf} [ a ] = v \delta ' (g I + C)^{-2} A \delta + \tr [ (g I + C)^{-2} C ] ,
\end{align}
whereas \( a = \tfrac{1}{g^{2}} v \delta ' A \delta + \Oc_{P}(n^{-1/2}) \) and \( b = \tfrac{1}{g} v \delta ' A \delta + \Oc_{P}(n^{-1/2}) \), with \( \Ef_{\Qf} [ a b ] = \tfrac{1}{g^{3}} ( v \delta ' A \delta )^{2} + \Oc(n^{-1}) \). Plugging \refEq{eqChiSquareExpansion} and \refEq{eqExpectationA} into \refEq{eqExactDerivativeB}, and using \( - \tr [ (g I + C)^{-1} ] + \tr [ (g I + C)^{-2} C ] = - g \tr [ (g I + C)^{-2} ] \), shows that, uniformly for \( g \) in any compact subset of \( (0, \infty) \),
\begin{align}
\label{eqDerivativeB}
2 M = & \underbrace{ v \delta ' (g I + C)^{-2} A \delta - g \tr [ (g I + C)^{-2} ] }_{\text{known variance case}} \nonumber \\
& + \frac{ v \delta ' A \delta }{ n g^{2} } \Big ( K + 1 - \frac{ v \delta ' A \delta }{ g } \Big ) + \Oc(n^{-2}) .
\end{align}
Hence, not knowing \( \sigma \) changes the derivative of the known variance case only by a term of order \( n^{-1} \). The Neumann series \( (g I + C)^{-2} = \tfrac{1}{g^{2}} ( I - \tfrac{2}{g} C + \Oc(n^{-2}) ) \) then implies
\begin{align}
\label{eqExpansionB}
2 M = & \tfrac{1}{g^{2}} \tr [vA \delta \delta ' - g I ] - \tfrac{2}{g^{3}} \Big ( v \delta ' C A \delta - g \tr [ C ] \Big ) \nonumber \\
& + \frac{ v \delta ' A \delta }{ n g^{2} } \Big ( K + 1 - \frac{ v \delta ' A \delta }{ g } \Big ) + \Oc(n^{-2}) .
\end{align}

For large \( n \) the optimal \( g \) solves \( \tr [vA \delta \delta ' - g I] = 0 \), hence, as in the known variance case,
\begin{align}
\label{eqLeadingB}
g_{0} := \tfrac{\tr[vA \delta \delta ' ]}{K-1} = \tfrac{2}{K} \delta ' A \delta = \tfrac{2}{K} \Big ( \sum_{k=2}^{K} \delta_{k}^{2} - \tfrac{2}{K-1} \sum_{k =2}^{K} \sum_{l > k}^{K} \delta_{k} \delta_{l} \Big) .
\end{align}
This zero is a maximiser, since the leading term \( \tfrac{1}{g^{2}} ( v \delta ' A \delta - g (K-1) ) \) is positive for \( g < g_{0} \) and negative for \( g > g_{0} \). The solution is again independent of \( n \) and the ratios \( q_{k} \).

Substituting \( g = g_{0} + g_{1} + \Oc(n^{-2}) \) with \( g_{1} = \Oc(n^{-1}) \) into \refEq{eqExpansionB}, using \( v \delta ' A \delta / g_{0} = K-1 \), and collecting the terms of order \( n^{-1} \) gives \( (K-1) g_{1} = 2 \tr [C] - \tfrac{2}{g_{0}} v \delta ' C A \delta + \tfrac{2}{n} v \delta ' A \delta \). Hence, the optimal \( g \) satisfies
\begin{align}
\label{eqFirstCorrectionB}
g = \tfrac{2}{K} \delta ' A \delta \, \big ( 1 + \tfrac{2}{n} \big ) + \tfrac{4}{K n} \Big ( \tr [ A Q^{-1} ] - (K-1) \frac{ \delta ' A Q^{-1} A \delta }{ \delta ' A \delta } \Big ) + \Oc(n^{-2}) .
\end{align}
Compared to the known variance case, the only difference up to this order is the additional factor \( 1 + \tfrac{2}{n} \) on the leading term. In particular, when \( A Q^{-1} \) is proportional to the identity, which includes the case \( K = 2 \), the optimal \( g \) is \( \tfrac{2}{K} \delta ' A \delta \, ( 1 + \tfrac{2}{n} ) + \Oc(n^{-2}) \) and no longer exactly equal to \( g_{0} \). \( \hfill \qed \)

\paragraph{Second order difference with the known variance case.} Let \( g^{A} \) and \( g^{B} \) denote the optimal \( g \) in the known and unknown variance case respectively, and let \( M^{A} \) be the derivative of the known variance case, that is, \( 2 M^{A} = v \delta ' (g I + C)^{-2} A \delta - g \tr [ (g I + C)^{-2} ] \). By \refEq{eqFirstCorrectionB} we have \( g^{B} - g^{A} = \tfrac{2}{n} g_{0} + \Oc(n^{-2}) \). To derive the term of order \( n^{-2} \), write
\begin{align}
\alpha := & v \delta ' A \delta = (K-1) g_{0} , \nonumber \\
\beta := & v \delta ' C A \delta = \tfrac{1}{n} v^{2} \delta ' A Q^{-1} A \delta , \nonumber \\
\tau := & \tr [ C ] = \tfrac{1}{n} v \tr [ A Q^{-1} ] .
\end{align}
Firstly, the central moments \( 2 \nu, 8 \nu \) and \( 12 \nu^{2} + 48 \nu \) of orders two, three and four of \( V \sim \chi^{2}_{\nu} \) with \( \nu = n - K \) extend \refEq{eqChiSquareExpansion} to
\begin{align}
\label{eqChiSquareExpansionTwo}
(n-1) \Ef_{\Qf} \Big [ \frac{1}{V + b} \, \Big | \, \vec{R} \Big ] = & 1 + \tfrac{1}{n} ( K + 1 - b ) \nonumber \\
& + \tfrac{1}{n^{2}} \big ( b^{2} - (2 K + 5) b + (K+1)(K+2) \big ) + \Oc(n^{-3}) .
\end{align}
Secondly, as \( a \) and \( b \) are quadratic forms in the normally distributed \( \vec{R} \) with covariance \( \tfrac{4}{g^{3}} \beta + \Oc(n^{-2}) \), we have
\begin{align}
\Ef_{\Qf} [ a ] = & \tfrac{1}{g^{2}} \alpha - \tfrac{2}{g^{3}} \beta + \tfrac{1}{g^{2}} \tau + \Oc(n^{-2}) , \nonumber \\
\Ef_{\Qf} [ b ] = & \tfrac{1}{g} \alpha - \tfrac{1}{g^{2}} \beta + \tfrac{1}{g} \tau + \Oc(n^{-2}) , \nonumber \\
\Ef_{\Qf} [ a b ] = & \tfrac{1}{g^{3}} \alpha^{2} - \tfrac{3}{g^{4}} \alpha \beta + \tfrac{2}{g^{3}} \alpha \tau + \tfrac{4}{g^{3}} \beta + \Oc(n^{-2}) , \nonumber \\
\Ef_{\Qf} [ a b^{2} ] = & \tfrac{1}{g^{4}} \alpha^{3} + \Oc(n^{-1}) .
\end{align}
Plugging these into \refEq{eqExactDerivativeB} refines \refEq{eqDerivativeB} to
\begin{align}
\label{eqDerivativeBTwo}
g^{2} \, 2 M = & g^{2} \, 2 M^{A} + \tfrac{1}{n} \Big ( (K+1) \alpha - \tfrac{1}{g} \alpha^{2} \Big ) + R(g) + \Oc(n^{-3}) , \\
\text{where } R(g) := & \tfrac{1}{n} \Big ( (K+1) ( \tau - \tfrac{2}{g} \beta ) + \tfrac{3}{g^{2}} \alpha \beta - \tfrac{2}{g} \alpha \tau - \tfrac{4}{g} \beta \Big ) \nonumber \\
& + \tfrac{1}{n^{2}} \Big ( \tfrac{1}{g^{2}} \alpha^{3} - \tfrac{2 K + 5}{g} \alpha^{2} + (K+1)(K+2) \alpha \Big ) = \Oc(n^{-2}) .
\end{align}
Thirdly, let \( g^{A} = g_{0} + g_{1}^{A} + \Oc(n^{-2}) \) with \( g_{1}^{A} = \tfrac{2}{K-1} ( \tau - \beta / g_{0} ) \), and \( g^{B} - g^{A} = \tfrac{2}{n} g_{0} + d + \Oc(n^{-3}) \) with \( d = \Oc(n^{-2}) \). Collecting the terms of order \( n^{-2} \) in \refEq{eqDerivativeBTwo} and in the corresponding expansion of \( g^{2} \, 2 M^{A} \), and using \( \alpha / g_{0} = K-1 \), yields
\begin{align}
(K-1) d = & \tfrac{2}{g_{0}^{2}} \beta \cdot \tfrac{2}{n} g_{0} + \tfrac{(K-1)^{2}}{n} \big ( g_{1}^{A} + \tfrac{2}{n} g_{0} \big ) + R(g_{0}) \nonumber \\
= & \tfrac{1}{n} \Big ( (K+1) \tau - (K+3) \tfrac{1}{g_{0}} \beta \Big ) + \tfrac{6 (K-1)}{n^{2}} g_{0} .
\end{align}
Hence,
\begin{align}
\label{eqSecondOrderDifference}
g^{B} - g^{A} = & \tfrac{2}{n} g_{0} + \tfrac{2}{K n^{2}} \Big ( 6 \delta ' A \delta + (K+1) \tr [ A Q^{-1} ] \nonumber \\
& - (K+3) (K-1) \frac{ \delta ' A Q^{-1} A \delta }{ \delta ' A \delta } \Big ) + \Oc(n^{-3}) .
\end{align}
Thus, at order \( n^{-2} \) the difference between the two cases is no longer a rescaling of \( g_{0} \), as it depends on \( Q \) and on the direction of \( \delta \). For \( K = 2 \), where \( g^{A} = \delta^{2} \) exactly, \( A = 1 \) and \( Q = q_{1} q_{2} \), this reduces to
\begin{align}
g^{B} = \delta^{2} \Big ( 1 + \tfrac{2}{n} + \tfrac{6}{n^{2}} \Big ) - \frac{2}{n^{2} q_{1} q_{2}} + \Oc(n^{-3}) .
\end{align}
In the balanced case with general \( K \geq 2 \), where \( g^{A} = g_{0} \) exactly and \( A Q^{-1} = \tfrac{K^{2}}{K-1} I \), it reduces to
\begin{align}
g^{B} = g_{0} \Big ( 1 + \tfrac{2}{n} + \tfrac{6}{n^{2}} \Big ) - \frac{4 K}{n^{2}} + \Oc(n^{-3}) .
\end{align}

\subsection{Proof of \refThm{thmSaviAncova}}
\label{appSaviAncova}
Recall that the ANCOVA model in matrix form is given by \( Y^{n} = Z_{n} \beta - L_{n} \varphi + \epsilon^{n} \). For \( t \geq 1 \) let \( \hat{\beta}_{t} := (Z_{t}'Z_{t})^{-1} Z_{t}' Y^{t} \in \R^{p+1} \) and \( \hat{B}_{t} = (Z_{t}'Z_{t})^{-1} Z_{t}' L_{t} \in \R^{(p+1) \times (K -1)} \) be the coefficients of the least-squares regression of the observations and of the labels on a constant and the covariates. For \( t \geq p+2 \) let 
\begin{align}
\hat{y}_{t} := z_{t}' \hat{\beta}_{t-1}, \quad \vec{q}_{t}^{Z} := \hat{B}_{t-1}' z_{t} ,  \quad \varsigma_{t} := z_{t}' (Z_{t-1}'Z_{t-1})^{-1}z_{t}
\end{align}
be the predictions of \( y_{t} \) and of the label \( \vec{e}_{k_{t}} \) with respect to the earlier observations, and the error of the prediction \( \hat{y}_{t} \) has variance \( \sigma^{2} (1+ \varsigma_{t}) \). 

\begin{lemma}[The generalised Helmert matrix]
\label{lemHelmertMatrixGeneralised}
For \( n \geq p+2 \) we define the generalised Helmert matrix \( \breve{H}^{Z}_{n} \in \R^{n \times n} \) with the first \( p+1 \) (nuisance) rows given by \( (Z_{n}'Z_{n})^{-\tfrac{1}{2}} Z_{n}' \), where \( (Z_{n}'Z_{n})^{-\tfrac{1}{2}} \) is any matrix \( T \) with \( T Z_{n}'Z_{n} T' = I_{p+1} \), such as a Cholesky decomposition, or an inverse based on the \( QR \)-decomposition of \( Z_{n} \), and for the \( t \)-th row for \( t \in [p+2 : n] \) given by:  
\begin{align}
\tfrac{1}{\sqrt{1+ \varsigma_{t}}}  \Big ( - z_{t}' ( Z_{t-1}' Z_{t-1})^{-1} Z_{t-1}', 1, 0, \ldots, 0 \Big ) ,
\end{align}
where the \( 1 \) is in position \( t \). We write \( H^{Z}_{n} \in \R^{ (n - (p+1)) \times n } \) for the matrix \( \breve{H}^{Z}_{n} \) without the first \( p+1 \) rows. Then: 

\noindent \textbf{(a)} Orthonormality: \( \breve{H}^{Z}_{n} \breve{H}_{n}^{Z \prime } = \breve{H}_{n}^{Z \prime } \breve{H}^{Z}_{n} = I_{n} \), 

\noindent \textbf{(b)} for all \( \breve{a} \in \R^{n} \): The first \( p+1 \) entries of \( \breve{H}_{n}^{Z} \breve{a} \) are \( (Z_{n}'Z_{n})^{1/2} \) times the coefficients of the regression of \( a \) on \( Z_{n} \) and for \( t \geq p +2 \): \( (\breve{H}_{n}^{Z} \breve{a})_{t} = \tfrac{ a_{t} - \hat{a}^{Z}_{t}}{ \sqrt{ 1 + \varsigma_{t} }} \), where \( \hat{a}^{Z}_{t} \) is the fitted value at \( z_{t} \) of the regression of \( a_{1}, \ldots, a_{t-1} \) on \( Z_{t-1} \), and note that \( (\breve{H}_{n}^{Z} \breve{a})_{t} \) depend only on \( a_{1}, \ldots, a_{t} \) and not on \( n \). 

\noindent \textbf{(c)} \( H_{n}^{Z} Z_{n} = 0 \), \( H_{n}^{Z} H_{n}^{Z \prime } = I_{n-p-1} \), and \( H_{n}^{Z \prime } H_{n}^{Z} = M_{n} = I_{n} - Z_{n} (Z_{n} ' Z_{n})^{-1} Z_{n}'  \). %

\noindent The assertions result from direct computations; \refLem{lemHelmertMatrix} is a special case. \( \hfill \diamond \)
\end{lemma}

As in \refApp{appthmSaviA} normal errors imply a likelihood with in the exponential the term \( \| Y^{n} - Z_{n} \beta + L_{n} \varphi \|^{2} = \| \breve{H}^{Z}_{n} (Y^{n} - Z_{n} \beta + L_{n} \varphi ) \|^{2} \). More explicitly,
\begin{align}
\nonumber
\breve{H}^{Z}_{n} Y^{n} = \begin{pmatrix}
(Z_{n}' Z_{n})^{1/2} \hat{\beta}_{n} \\
W^{n,Z}
\end{pmatrix}
\quad
\breve{H}^{Z}_{n} Z_{n} = \begin{pmatrix}
(Z_{n}' Z_{n})^{1/2}  \\
0
\end{pmatrix}
\quad
\breve{H}^{Z}_{n} L_{n} = \begin{pmatrix}
(Z_{n}' Z_{n})^{1/2} \hat{B}_{n} \\
- X^{Z}_{n}
\end{pmatrix} ,
\end{align}
where \( W^{n,Z} := (W_{p+2}^{Z}, \ldots, W_{n}^{Z}) \in \R^{n - p-1} \), and where \( X_{n}^{Z} \in \R^{(n - p-1) \times (K-1)}\) has rows \( x_{p+2}^{Z \prime }, \ldots, x_{n}^{Z \prime } \): 
\begin{align}
W_{t}^{Z} := \tfrac{1}{\sqrt{1 + \varsigma_{t} }} (Y_{t} - z_{t} ' \hat{\beta}_{t-1}) \in \R, x_{t}^{Z} = \tfrac{1}{\sqrt{1 + \varsigma_{t} }} ( \hat{B}_{t-1}' z_{t} - \vec{e}_{k_{t}}) \in \R^{K-1} .
\end{align}
The prediction errors \( W_{t}^{Z} \)s are the recursive residuals of \citet{brown1975techniques}. Repeating the proofs of \refThm{thmSaviA} and \refThm{thmSaviAnova} yields the results. \( \hfill \qed \)

\subsection{Proof of \refThm{thmForcedNormalErrorsPb}}
\label{appForcedNormalErrorsPb}
We first prove the assertions under the assumption that \( E^{\vec{\delta}, B} \) is a martingale before considering the supermartingale case. The first part involves showing that \( U^{n}  := W^{n} / \| W^{n} \| \) under \( f \) is uniformly distributed on the unit sphere. Zinger's theorem then yields the result: 

\begin{thm}[Zinger's theorem] %
\label{thmZinger}
Let \( Y_{t} = \mu + \sigma \epsilon_{t} \) for \( t \in [n] \) and \( n \geq 6 \) with iid \( \epsilon_{t} \) that have a density, then the following are equivalent:
\begin{enumerate}[(a)]
\item The errors are normally distributed 
\item The direction \( U^{n}=W^{n}/\|W^{n}\| \) of the prediction errors is uniformly distributed on the unit sphere. 
\item If \( D_{1}=Y_{2}-Y_{1} \), \( D_{2}=Y_{4}-Y_{3} \), \( D_{3}=Y_{6}-Y_{5} \), then 
\begin{align}
\Bigl(\frac{|D_1|}{|D_3|},\ \frac{|D_2|}{|D_3|}\Bigr) \isDist \Bigl(\frac{|Z_1|}{|Z_3|},\ \frac{|Z_2|}{|Z_3|}\Bigr), \text{ for some } Z_{1}, Z_{2}, Z_{3} \iidSim \Nc(0, 1). 
\end{align}
\end{enumerate}
A random variable \( U^{n} \in \Sf^{n-2} \subset \R^{n-1} \) is uniformly distributed if \( O U^{n} \isDist U^{n} \) for all \( O \) from the orthogonal group. The uniform distribution on \( \Sf^{n-2} \) is unique and \( U^{m} \isDist Z^{m} / \| Z^{m} \| \), where \( Z^{m} \sim \Nc(0, I_{m}) \) for \( m=n-1 \), see \refLem{lemLengthDirection}. \( \hfill \diamond \)
\end{thm}
\begin{proof}
\textbf{(a) to (b):} Without loss of generality we assume \( \epsilon_{t} \iidSim \Nc(0,1) \). By \refLem{lemHelmertMatrix}, \( \tfrac{W^{n}}{\sigma} := H_{n} \tfrac{Y^{n}}{\sigma} \sim \Nc(0, I_{n-1}) \). Let \( O \) be from the orthogonal group, then \( O \tfrac{W^{n}}{\sigma} \sim \Nc(0, O O') = \Nc(0, I_{n-1}) \). Thus, \( O W^{n} \isDist  W^{n} \), and as \( \| O W^{n} \| = \| W^{n} \| \), we get \( O U^{n} = O W^{n} / \| O W^{n} \| \isDist W^{n} / \| W^{n} \| = U^{n} \). 

\textbf{(b) to (c):} Note that \( D_{j} := c_{j}' Y^{n}  \) with \( c_{j}' 1 = 0 \), then by \refLem{lemHelmertMatrix} \( D_{j} =b_{j} ' W^{n} \) for \( b_{j} := H_{n}  c_{j} \). Because \( c_{j} \perp c_{l} \) and \( \| c_{j} \| = \sqrt{2} \) so are \( b_{1}, b_{2}, b_{3} \). The ratios depend on \( W^{n} \) only via its direction. By (b) and \refLem{lemLengthDirection}, \( U^{n} \isDist Z^{n-1} / \| Z^{n-1} \| \) with \( Z^{n-1} \sim \Nc(0, I_{n-1}) \), for which \( b_{j}' Z^{n-1} \iidSim \Nc(0, 2) \). Hence, with \( Z_{j} := b_{j}' Z^{n-1} / \sqrt{2} \), 
\begin{align}
\nonumber
\Bigg ( \frac{ |D_{1}|}{ |D_{3}|}, \frac{ |D_{2}|}{ |D_{3}| }  \Bigg ) = \Bigg ( \frac{ |b_{1}' U^{n}  |}{ |b_{3}' U^{n} |}, \frac{ |b_{2}' U^{n}  |}{ | b_{3}' U^{n} | }  \Bigg ) \isDist  \Bigg ( \frac{ \sqrt{2}  |Z_{1} |}{\sqrt{2}  | Z_{3} |} , \frac{ \sqrt{2} |Z_{2}  |}{ \sqrt{2}  |Z_{3} | }  \Bigg) , \text{ where } Z_{1}, Z_{2}, Z_{3} \iidSim \Nc(0,1 ). 
\end{align}
\textbf{(c) to (a):} The differences \( D_{1}, D_{2}, D_{3} \) are iid, symmetric around zero, and almost surely not zero since \( f \) is a density. Let 
\begin{align}
L_{j} := \log D_{j}^{2}, \quad g(t) := \Ef [ e^{i L_{1} t}]  \text{ for } t \in \R .
\end{align}
The characteristic function of \( L_{1} - L_{3}, L_{2} - L_{3} \) at \( (t, \tilde{t}) \) is
\begin{align}
\Ef [ \exp ( i t L_{1} + i \tilde{t} L_{2} - i ( t + \tilde{t}) L_{3}) ] = g(t) g(\tilde{t}) g( - t - \tilde{t}) , 
\end{align}
which by (c) is equal to \( g_{0}(t) g_{0}(\tilde{t}) g_{0}( - t - \tilde{t})   \), where \( g_{0}(t)  = ( 4 \sigma^{2})^{it} \Gamma ( 1/2 + i t) / \Gamma( 1/2)  \) is the characteristic function of \( L_{1} \) under normal errors, since then \( D_{1}^{2} \isDist 2 \sigma^{2} Z^{2} \). With \( \tilde{t}  = -t \) and \( g(-t) = \overline{g(t)}  \), \( |g(t)|^{2} = |g_{0}(t)|^{2} \). The gamma function has no zeroes, so \( g_{0} \) has none, and by the equality of the moduli neither has \( g \), thus, \( | g/g_{0} | = 1 \). 

With the same modulus \( g \) and \( g_{0} \) can still differ in phase. Indeed, letting \( g(t) := g_{0}(t) e^{i ct } \) for some \( c \in \R \) still has \( g(t) g(\tilde{t}) g( - t - \tilde{t}) = g_{0}(t) g_{0}(\tilde{t}) g_{0}( - t - \tilde{t}) \) and \( | e^{i ct }| = 1 \). This corresponds to a common scaling of \( D_{j} \). We show that arbitrary scales is all that remains. Consider \( g(t) = g_{0}(t) e^{i a(t)} \) for some continuous function \( a \) with \( a(0)= 0 \). The functional equality between \( g \) and \( g_{0} \) implies that 
\begin{align}
e^{i ( a(t) + a(\tilde{t}) + a(- t - \tilde{t})} = 1 , \text{ thus }, a(t) + a(\tilde{t}) + a(- t - \tilde{t}) = 2 \pi C(t, \tilde{t}), 
\end{align}
for some \( C(t, \tilde{t}) \in \Z \). The left hand side is continuous in \( t, \tilde{t} \), thus, \( C \) is constant. By \( t=\tilde{t} = 0 \), \( C= 0 \) and with \( \tilde{t} = 0 \), we get \( a(-t) = - a(t) \), hence, \( a(t + \tilde{t}) = a(t) + a(\tilde{t}) \), therefore, \( a(t) = ct \) where \( c := a(1) \). This implies that \( L_{1}  \isDist c  + L_{0} \), where \( L_{0} := \log ( 2 \sigma^{2} Z^{2}) \) for some \( Z \sim \Nc(0, 1) \). Hence, \( D_{1}^{2} \isDist \kappa^{2} Z^{2} \) with some \( \kappa > 0  \), thus, \( |D_{1} | \isDist \kappa |Z| \) and by symmetry \( D_{1} \sim \Nc(0, \kappa^{2}) \). Cram\`{e}r's theorem and the iid assumption implies that all errors are normally distributed. 
\end{proof}

We are going to show by induction that \( U^{m} = W^{m} / \| W^{m} \| \) is uniformly distributed on \( \Sf^{m-1} \) under \( f \), where \( m = n-1 \), \( W^{m} = (W_{1}, \ldots, W_{m}) \), and \( \Fc_{B,m} = \sigma(U^{m}) \) as before. For the base case, note that \( U^{1} = W_{1} / | W_{1} | \) is the sign of \( Y_{2} - Y_{1} = \sigma ( \epsilon_{2} - \epsilon_{1} ) \). As the errors are iid with a density, \( \epsilon_{2} - \epsilon_{1} \neq 0 \) almost surely, and symmetric around zero, we know that \( U^{1} \) takes the values \( -1 \) and \( +1 \) with probability \( 1/2 \) each, which is the uniform distribution on \( \Sf^{0} = \{ -1, +1 \} \).

The induction steps involves assuming \( U^{m} \) being uniformly distributed on \( \Sf^{m-1} \). The next direction is \( U^{m+1} = ( U^{m} \cos(\theta), \sin(\theta) ) \in \Sf^{m} \), where \( \cos(\theta) := \| W^{m} \| / \| W^{m+1} \| > 0 \) and \( \sin ( \theta ) := W_{m+1} / \| W^{m+1} \| \), thus, \( \theta :=  \tan^{-1} ( W_{m+1} / \| W^{m} \| )  \), see \refFig{figAngle}. Working with the directions \( U^{m+1} \) directly is tough so we augment it with an auxiliary length variable as justified by the following lemma: 
\begin{lemma}[Length and direction]
\label{lemLengthDirection}
Let \( m \geq 1 \).
\begin{enumerate}[(a)]
\item If \( Z^{m} \sim \Nc(0, I_{m}) \), then \( \| Z^{m} \| \sim \chi_{m} \), \( U^{m} := Z^{m} / \| Z^{m} \| \) is uniformly distributed on \( \Sf^{m-1} \), and \( \| Z^{m} \| \perp U^{m} = Z^{m} / \| Z^{m} \| \).
\item If \( U^{m} \) is uniformly distributed on \( \Sf^{m-1} \) and \( \rho_{m} \sim \chi_{m} \) with \( \rho_{m} \perp U^{m} \), then \( \rho_{m} U^{m} \sim \Nc(0, I_{m}) \). 
\item One more coordinate: Let \( U^{m} \in \Sf^{m-1} \), \( \Omega_{1} > 0 \) and \( \Omega_{2} \in \R \) be random, and \( Z^{m+1} := ( \Omega_{1} U^{m}, \ \Omega_{2} ) \in \R^{m+1} \). Then \( Z^{m+1} \sim \Nc(0, I_{m+1}) \) if and only if
\begin{enumerate}[(1)]
\item \( U^{m} \) is uniformly distributed on \( \Sf^{m-1} \),
\item \( ( \Omega_{1}, \Omega_{2} ) \isDist ( \rho_{m}, Z ) \), where \( \rho_{m} \sim \chi_{m} \), \( Z \sim \Nc(0,1) \) and \( \rho_{m} \perp Z \),
\item \( ( \Omega_{1}, \Omega_{2} ) \perp U^{m} \).
\end{enumerate}
\end{enumerate}
Thus, uniformly distributed directions \( U^{m} \) on \( \Sf^{m-1} \) are normally distributed with forgotten/marginalised out lengths. They become normal again if we augment them with an independent length \( \rho_{m} \sim \chi_{m} \) as \( Z^{m} = \rho_{m} U^{m} \sim \Nc(0, I_{m}) \). \( \hfill \diamond \)
\end{lemma}

\begin{proof}
\textbf{(a):} For \( O \) from the orthogonal group \( O Z^{m} \isDist Z^{m} \) and \( \| O Z^{m} \| = \| Z^{m} \| \):
\begin{align}
( \| Z^{m} \|, O Z^{m} / \| Z^{m} \| ) = ( \| O Z^{m} \|, O Z^{m} / \| O Z^{m} \| ) \isDist ( \| Z^{m} \|, Z^{m} / \| Z^{m} \| ) .
\end{align}
Thus, the conditional distribution of \( Z^{m} / \| Z^{m} \| \) given \( \| Z^{m} \| \) is invariant under all \( O \), so it is the uniform distribution, whatever the value of \( \| Z^{m} \| \). This shows both uniformity and independence. 

\textbf{(b):} By (a), \( (\rho_{m}, U^{m}) \isDist ( \| Z^{m} \|, \tfrac{Z^{m}}{ \| Z^{m} \|} ) \), hence, \( \rho_{m} U^{m} \isDist \| Z^{m} \| \cdot \tfrac{Z^{m}}{ \| Z^{m} \|} = Z^{m} \).

\textbf{(c):} We assume (1)--(3). The triplet \( ( \Omega_{1}, \Omega_{2}, U^{m} ) \) has the same distribution as \( ( \rho_{m}, Z, U^{m} ) \) with \( \rho_{m}, Z, U^{m} \) independent. Applying the map \( (x_{1}, x_{2}, u) \mapsto (x_{1} u, x_{2}) \) to both triplets yields \( Z^{m+1} \isDist ( \rho_{m} U^{m}, Z ) \). By (b), \( \rho_{m} U^{m} \sim \Nc(0, I_{m}) \), and \( Z \sim \Nc(0,1) \) is independent of it. Hence, \( ( \rho_{m} U^{m}, Z ) \sim \Nc(0, I_{m+1}) \). 

For the converse: Let \( Z^{m+1} = (Z^{m}, Z_{m+1}) \sim \Nc(0, I_{m+1}) \). Then \( Z^{m} \sim \Nc(0, I_{m}) \perp Z_{m+1} \sim \Nc(0,1) \). Note that \( \Omega_{1} = \| Z^{m} \| \), \( U^{m} = Z^{m} / \| Z^{m} \| \) and \( \Omega_{2} = Z_{m+1} \). By (a), \( \Omega_{1} \sim \chi_{m} \), \( U^{m} \) is uniformly distributed and \( \Omega_{1} \perp U^{m} \). As \( \Omega_{2} \) is independent of \( ( \Omega_{1}, U^{m} ) \), (1)--(3) follow.
\end{proof}

Let \( \tilde{\rho}_{m+1} \sim \chi_{m+1} \) be an auxiliary length that is independent of the data and construct %
\begin{align}
\nonumber
Z^{m+1} := \tilde{\rho}_{m+1} U^{m+1} = (\Omega_{1} U^{m}, \Omega_{2}), \text{ where } \Omega:=(\Omega_{1}, \Omega_{2}) := \tilde{\rho}_{m+1} ( \cos \theta, \sin \theta) \in \R^{2} . 
\end{align}
Hence, uniformity of \( U^{m+1} \) follows once (2) and (3) of \refLem{lemLengthDirection}(c) are shown, as (1) is our induction hypothesis. 

To derive condition (2) we write \( \Omega^{0} := (\rho_{m}, Z) \) for the target and show that \( \Omega \isDist \Omega^{0} \) by matching their mgfs at every parameter \( c := (c_{1}, c_{2}) \in \R^{2} \). By the independence of \( \tilde{\rho}_{m+1} \) from the data, the definition of \( \Omega(\tilde{\rho}_{m+1}, \theta)  \) and the mgf \( \Phi_{m+1} \) of a \( \chi_{m+1} \) distribution, we have %
\begin{align}
\label{eqMgfV}
\Ef [ e^{c' \Omega} \, | \, U^{m}, \theta ] = \Phi_{m+1} ( c_{1} \cos (\theta) + c_{2} \sin (\theta) ) , 
\end{align}
which equals \( \Phi_{m+1}(g(\theta)) \) at \( c = (a_{m}, b_{m+1}) \). The martingale assumption, that is, \( \Ef_{f} [ O^{\vec{\delta}, B}_{m+1} \, | \, \Fc_{B,m} ] = 1 \), then implies
\begin{align}
\Ef_{f} [ \Phi_{m+1}(g(\theta))  \, | \, \Fc_{B, m}]  & = \Phi_{m}(a_{m}) \exp( \tfrac{b_{m+1}^{2}}{2}) = \Ef [ e^{c ' \Omega^{0}} ], 
\end{align}
whenever \( c = ( a_{m}, b_{m+1} ) = \tilde{X}_{m} \vec{\delta} \), where \( \tilde{X}_{m} \in \R^{2 \times (K-1)} \) is the matrix with rows \( (X_{m}' U^{m})' \), where \( X_{m}' U^{m} \in \R^{K-1} \), and \( \vec{x}_{m+1}' \), so that \( a_{m} = (X_{m}' U^{m})' \vec{\delta} \). Indeed, the mgfs are equal for particular \( c \in \R^{2} \) that depend on \( \vec{\delta} \in \R^{K-1} \) and the \( m \) observations via \( \tilde{X}_{m} \in \Fc_{B,m} \). To extend the mgf equality, we require \( K \geq 3 \) and some linear %
independence property of \( \tilde{X}_{m} \). 

\begin{lemma}
\label{lemDesign}
Let \( K \geq 3 \) and suppose that the first three observations are from three different groups. Then for every \( m \geq 1 \) the rows of \( \tilde{X}_{m} \) are linearly independent \( f \)-almost surely. Hence, \( \{ \tilde{X}_{m} \vec{\delta} \, : \, \vec{\delta} \in \mathbb{Q}^{K-1} \} \) is dense in \( \R^{2} \). \( \hfill \diamond \)
\end{lemma}

\begin{proof}
Let \( \vec{a} := \vec{e}_{k_{1}} - \vec{e}_{k_{3}} \), \( \vec{b} := \vec{e}_{k_{2}} - \vec{e}_{k_{3}} \). These are linearly independent regardless of the choice of reference group. In the index \( m = t-1 \) used here, \( \vec{x}_{1} \) and \( \vec{x}_{2} \) are the \( \vec{x}_{2} \) and \( \vec{x}_{3} \) of \refThm{thmSaviA}. Consequently, \( \vec{x}_{1} \propto \vec{a} - \vec{b} \) and \( \vec{x}_{2} \propto \vec{a} + \vec{b} \) are linearly independent as well. For \( m = 1 \) note that \( X_{1}' U^{1} = \pm \vec{x}_{1} \), which is linearly independent of \( \vec{x}_{2} \). For \( m \geq 2 \) the rows of \( \tilde{X}_{m} \) are linearly dependent only if \( X_{m}' U^{m} \) is a multiple of \( \vec{x}_{m+1} \). As \( X_{m}' \) has rank at least two, because \( \vec{x}_{1} \) and \( \vec{x}_{2} \) are amongst its columns, the set of such \( u \in \R^{m} \) is a linear subspace of dimension at most \( m-1 \), which intersects \( \Sf^{m-1} \) in a set of surface measure zero. Since \( f \) is a density, \( U^{m} \) has a density on \( \Sf^{m-1} \) and the event has probability zero. Lastly, \( \vec{x}_{m+1} \neq 0 \) as at least two groups have been observed.
\end{proof}
Hence, with \( N_{\vec{\delta}} \) the null set of the martingale assumption at \( \vec{\delta} \) and \( N_{0} \) that of \refLem{lemDesign}, we have outside the null set \( N := N_{0} \cup \bigcup_{\vec{\delta} \in \mathbb{Q}^{K-1}} N_{\vec{\delta}} \) that the conditional mgf of \( \Omega \) given \( U^{m} \), computed from a regular conditional distribution, equals the mgf of \( \Omega^{0} \) at every \( c = \tilde{X}_{m} \vec{\delta} \) with \( \vec{\delta} \in \mathbb{Q}^{K-1} \). These points are dense in \( \R^{2} \), and both mgfs are finite and continuous on \( \R^{2} \), because \( \| \Omega \| = \tilde{\rho}_{m+1} \) and \( \| \Omega^{0} \| \) are \( \chi_{m+1} \) distributed. Thus, the equality holds at all \( c \in \R^{2} \), so the conditional distribution of \( \Omega \) given \( U^{m} \) is the distribution of \( \Omega^{0} \), whatever the value of \( U^{m} \). This yields both (2) and (3) of \refLem{lemLengthDirection}(c). Therefore, \( Z^{m+1} \sim \Nc(0, I_{m+1}) \) and by \refLem{lemLengthDirection}(a) its direction \( U^{m+1} \) is uniformly distributed on \( \Sf^{m} \), which completes the induction step. The assumption covers the steps \( m \in [1 : N-2] \), hence, \( U^{N-1} = W^{N-1} / \| W^{N-1} \| \), the direction of the prediction errors of \( N \geq 6 \) observations, is uniformly distributed on \( \Sf^{N-2} \), and normality follows from Zinger's theorem, \refThm{thmZinger} (b) to (a). 

\textbf{Supermartingale case:} Assume that \( \Ef_{f} [ O^{\vec{\delta}, B}_{m+1} \, | \, \Fc_{B,m} ] \leq 1 \) for every \( \vec{\delta} \in \R^{K-1} \). We show that equality must hold by considering circle averages, which then retrieves the martingale case. For \( c \in \R^{2} \) let 
\begin{align}
M_{u}(c) := & \Ef [ e^{c' \Omega} \, | \, U^{m} = u ] = \Ef_{f} [ \Phi_{m+1} ( c_{1} \cos (\theta) + c_{2} \sin (\theta) ) \, | \, U^{m} = u ] , \\
M_{0}(c) := & \Ef [ e^{c' \Omega^{0}} ] = \Phi_{m}(c_{1}) e^{c_{2}^{2}/2} .
\end{align}
The supermartingale assumption implies that \( M_{u}(c) \leq M_{0}(c) \) at \( c = \tilde{X}_{m} \vec{\delta} \). As in the martingale case, these points are dense in \( \R^{2} \) and both functions are continuous, hence, for all \( u \) outside a null set
\begin{align}
\label{eqMgfInequality}
M_{u}(c) \leq M_{0}(c) \quad \text{for all } c \in \R^{2} .
\end{align}
We write \( c \) in polar coordinates, \( c = r ( \cos (\varphi), \sin (\varphi) ) \) with some arbitrarily \( r > 0 \) fixed, and note that \( c_{1} \cos (\theta) + c_{2} \sin (\theta) = r \cos ( \varphi - \theta ) \). For every fixed \( \theta \) the integral over a full period of \( \varphi \) does not depend on \( \theta \):
\begin{align}
\frac{1}{2 \pi} \int_{0}^{2 \pi} \Phi_{m+1} ( r \cos ( \varphi - \theta ) ) \der \varphi
= \frac{1}{2 \pi} \int_{0}^{2 \pi} \Phi_{m+1} ( r \cos ( \varphi ) ) \der \varphi =: J(r) .
\end{align}
Hence, by Tonelli, the average of \( M_{u} \) over the circle of radius \( r \) equals \( J(r) \), whatever the conditional distribution of \( \theta \) is. By \refEq{eqMgfDirectionsNormal}, \( M_{0} \) is the same expression with \( \theta \) distributed as under \( P \in \Pc_{B} \), so its average over this circle is \( J(r) \) as well. Thus,
\begin{align}
\frac{1}{2 \pi} \int_{0}^{2 \pi}
\big [ M_{0} - M_{u} \big ] ( r \cos (\varphi), r \sin (\varphi) ) \der \varphi = 0 .
\end{align}
By \refEq{eqMgfInequality} the integrand is nonnegative, and it is continuous in \( \varphi \), hence, it vanishes. As \( r > 0 \) was arbitrary, \( M_{u}(c) = M_{0}(c) \) for all \( c \in \R^{2} \), and the proof continues as in the martingale case. \( \hfill \qed \)

\end{document}